\documentclass[11pt,letterpaper]{article}
\usepackage[margin=1.15in]{geometry}
\usepackage[T1]{fontenc}
\usepackage{lmodern}
\usepackage{microtype}
\usepackage{mathrsfs}
\usepackage[numbers,sort&compress]{natbib}
\usepackage{enumerate}
\usepackage{amsmath,amssymb,amsthm}
\usepackage{mathtools}
\usepackage{stmaryrd}
\usepackage{booktabs}
\usepackage{array}
\usepackage{turnstile}

\usepackage{xcolor}
\definecolor{linkblue}{RGB}{19,65,112}
\usepackage[colorlinks,allcolors=linkblue,pdfusetitle,bookmarksnumbered]{hyperref}
\hypersetup{pdfauthor={Md. Aquil Khan},pdftitle={Modal Logics for Covering Systems in Rough Set Theory}}

\theoremstyle{plain}
\newtheorem{theorem}{Theorem}
\newtheorem{proposition}[theorem]{Proposition}
\newtheorem{lemma}[theorem]{Lemma}
\newtheorem{corollary}[theorem]{Corollary}

\theoremstyle{remark}
\newtheorem{example}[theorem]{Example}

\theoremstyle{definition}
\newtheorem{definition}[theorem]{Definition}

\newtheorem*{note*}{Note}

\newcommand{\tu}{{\mathord{\vartriangle}}}
\newcommand{\td}{\triangledown}
\newcommand{\lo}{\square}
\newcommand{\lod}{\lozenge}
\newcommand{\CS}{\mathcal C}
\newcommand{\BS}{\mathcal B}
\newcommand{\Lang}{\mathcal L}
\newcommand{\Langb}{\mathcal L_{\square}}
\newcommand{\Langu}{\mathcal L_{\tu}}
\newcommand{\MCS}{\mathbb M}
\newcommand{\Hc}{\mathsf H_0}
\newcommand{\HC}{\mathsf H_{C_3}}
\newcommand{\HCprime}{\mathsf H'_{C_3}}
\newcommand{\Hp}{\mathsf H_+}
\newcommand{\Hi}{\mathsf{H}_i}
\newcommand{\Hm}{\mathsf{H}_-}
\newcommand{\Ha}{\mathsf{H}_@}
\newcommand{\truth}[1]{\llbracket #1 \rrbracket}
\newcommand{\semcon}[2]{\sdtstile{#1}{#2}}
\newcommand{\md}{\operatorname{md}}

\title{\LARGE\bfseries Modal Logics for Covering Systems\\in Rough Set Theory}
\author{Md. Aquil Khan\\[4pt]
\small Department of Mathematics, Indian Institute of Technology Indore\\
\small Indore 453552, India\\
\small\href{mailto:aquilk@iiti.ac.in}{\texttt{aquilk@iiti.ac.in}}}
\date{}
\begin{document}
\maketitle
\begin{abstract}
We investigate modal logics for five covering systems in rough set theory,
comprising two dual and three nondual systems. We obtain sound and strongly
complete Hilbert-style deductive systems using bounded morphic representations,
auxiliary Kripke models, and canonical covering constructions. Three of these
systems use finitely many axiom schemes, while the other two use infinite families
of schemes. Four logics admit alternative deductive characterizations via
translations into the normal modal systems $\mathrm{KTB}$, $\mathrm{S4}$, and
$\mathrm{KDB}$. We also give an equivalent axiomatization of one logic using
theoremhood in $\mathrm{S5}$. All five logics have the finite-model property and
are decidable. The results illustrate how relational representations and bounded
morphisms can be employed in the study of nonnormal modal logics.
\end{abstract}

\section{Introduction}\label{S:1}

Rough set theory, introduced by Pawlak~\cite{Paw82,Paw91}, provides a
framework for approximating sets when available information does not suffice to
determine membership precisely. In the classical setting, an equivalence
relation on a universe determines a partition into information granules. The
lower approximation of a set is the union of the granules contained in it, and
the upper approximation is the union of the granules meeting it. These operators
are Boolean duals and can be interpreted as modalities of necessity and
possibility.

When information granules overlap, a covering rather than a partition provides
a natural basis for defining approximations. Covering-based rough set models
originated in the work of \.{Z}akowski~\cite{Zak83} and were developed
systematically by Pomyka{\l}a~\cite{Pom87}. A variety of constructions of
lower and upper approximations from coverings have since been proposed; see
\cite{YY12,SC15,KRT24} for surveys and comparative investigations.
The resulting pairs of operators need not be Boolean duals. We distinguish
dual covering systems, for which the basic modal language suffices, from
nondual systems, for which a bimodal language with independently interpreted
lower and upper modalities is appropriate.

From the perspective of modal logic, these systems provide a setting for the
study of nonnormal modalities and interactions between modalities. In particular,
an approximation operator may have a relational representation without giving
rise to a normal modal logic. This raises the question of how standard techniques
of modal logic, including canonical constructions, bounded morphisms, and
translations into normal modal logics, can be adapted to covering semantics.

Several covering semantics have already been axiomatized. In~\cite{MC16,MC18},
Ma and Chakraborty relate certain covering systems to familiar normal
modal logics. Patel, Khan, and Chakraborty~\cite{PKC21} obtain, among other
results, a common deductive system for $C_1$, $P_3$ and $C_{\mathrm{Gr}}$.
The nondual system $C_{\mathrm t}$ has also been studied in a bimodal
setting~\cite{Dut16}. The approximation operators of other covering systems,
however, require different modal principles and completeness arguments.

In this article, we investigate five covering systems: the dual systems $P_2$
and $C_3$, and the nondual systems $C_+$, $C_-$ and $C_@$. We obtain sound and
strongly complete deductive systems in their respective modal languages and
establish the finite-model property and decidability of the corresponding logics.

For $P_2$, we establish a bounded morphic representation
theorem showing that its logic coincides with the common
logic of $C_1$, $P_3$ and $C_{\mathrm{Gr}}$.
For $C_3$, we obtain a deductive system with finitely
many axiom schemes and establish its completeness using
auxiliary $\mathrm{S5}$ models. We also give an equivalent axiomatization
based on $\mathrm{S5}$ theoremhood. 
The logics of $P_2$ and $C_3$ are shown to be incomparable.
Finally, the relational representations of the two
covering systems yield alternative deductive
characterizations via translations into $\mathrm{KTB}$
and $\mathrm{S4}$, respectively, from which their
finite-model properties and decidability follow.

The three nondual systems have the same lower approximation operator but
different upper approximation operators. For $C_+$, the upper operator has a
relational representation in terms of a preorder. A single interaction scheme,
together with the common lower-approximation system and the $\mathrm{S4}$
principles for the Boolean dual of the upper modality, yields a finite
axiomatization. The completeness proof uses a bounded morphic representation
of structures equipped with a covering and a preorder. A filtration argument
combined with this representation yields finite covering countermodels.

For $C_-$ and $C_@$ we identify conditions on covering blocks that relate their
lower and upper approximation operators. These conditions yield a uniform
canonical construction for the two systems. Although the deductive systems
thus obtained involve an infinite family of axiom schemes, translations into
the normal modal system $\mathrm{KDB}$ provide alternative deductive
characterizations and establish their finite-model property and decidability.
The question of finite axiomatizability in the original bimodal language is
left open.

The article is organized as follows. Section~\ref{S:2} introduces the covering
systems and their approximation operators. Section~\ref{S:semantics} presents their modal semantics,
the relevant deductive systems and known axiomatizations,
and the bounded morphism results used in the subsequent
sections. Sections~\ref{S:P2} and
\ref{S:C3} treat the dual systems $P_2$ and $C_3$, respectively.
Sections~\ref{S:plus} and~\ref{S:minus} treat the nondual systems $C_+$ and
$C_-,C_@$. Section~\ref{S:conclusion} summarizes the results and discusses
remaining questions.

\section{Covering Systems}\label{S:2}

A \emph{covering system} consists of a covering space equipped
with a pair of lower and upper approximation operators.
This section introduces the underlying constructions and the
seventeen systems catalogued in~\cite{SC15,PKC21}, distinguishing
dual from nondual pairs. Their modal languages and semantics
are introduced in the next section.

\subsection{Covering Spaces and Basic Granules}\label{S:granules}

In the partition model of rough set theory, an equivalence
relation $R$ on a nonempty universe $W$ determines the
approximations
\begin{align*}
  \underline R(X) & :=\{x\in W:R(x)\subseteq X\},          \\
  \overline R(X)  & :=\{x\in W:R(x)\cap X\ne\varnothing\},
\end{align*}
where $X\subseteq W$ and $R(x):=\{y\in W:xRy\}$.
A class contained in $X$ provides definite support for membership
in $X$, while a class meeting $X$ provides possible support.
These operators are Boolean duals:
$\overline R(X)=W\setminus\underline R(W\setminus X)$.

Covering models allow the granules to overlap. An object may
therefore belong to several granules, and different ways of
using them yield different approximation
operators~\cite{YY12,SC15,Dee17}.

\begin{definition}[Covering space]\label{D:covspace}
  A \emph{covering space} is a pair $(W,\CS)$, where $W$
  is a nonempty set and
  $\CS\subseteq\wp(W)\setminus\{\varnothing\}$ satisfies
  $\bigcup\CS=W$. The members of $\CS$ are called
  \emph{blocks}. The covering space is \emph{finite} if
  $W$ is finite.
\end{definition}

\begin{example}\label{Ex:covspace}
  Let $W=\{a,b,c\}$ consist of samples with temperatures
  $t(a)=18$, $t(b)=20$, and $t(c)=22$ degrees Celsius.
  The bands $J_1=[18,21]$ and $J_2=[19,22]$ determine
  the blocks $S_j:=\{x\in W:t(x)\in J_j\}$:
  \begin{align*}
    S_1=\{a,b\},\qquad S_2=\{b,c\}.
  \end{align*}
  Thus $\CS=\{S_1,S_2\}$ covers $W$ but is not a partition:
  sample $b$ belongs to both blocks because its temperature
  lies in both bands.
\end{example}

We use $W$ and $U$ for universes and, unless otherwise specified, $X,Y,Z$ for
their subsets. For a map $f:U\to W$, write $f[Y]:=\{f(y):y\in Y\}$ for the image
of $Y\subseteq U$ and $f^{-1}[X]:=\{u\in U:f(u)\in X\}$ for the inverse image of
$X\subseteq W$. Fix a covering space $(W,\CS)$ and write $X^c:=W\setminus X$.
Unless stated otherwise, no finiteness assumption is imposed.
We introduce the constructions used to define the approximation
operators.

For $x\in W$, its \emph{intersection neighborhood} and
\emph{friend set} are
\begin{align*}
  N_{\CS}(x)
   & :=\bigcap\{C\in\CS:x\in C\}, \\
  F_{\CS}(x)
   & :=\bigcup\{C\in\CS:x\in C\}.
\end{align*}
These consist of the objects belonging to every block containing
$x$, or to at least one such block, respectively.

A \emph{minimal description} of $x$ is an inclusion-minimal
block containing $x$. The family of these blocks and its union
are denoted by
\begin{align*}
  \md_{\CS}(x)
   & :=\{C\in\CS:x\in C\text{ and }
  \nexists D\in\CS\;(x\in D\subsetneq C)\},\notag \\
  M_{\CS}(x)
   & :=\bigcup\md_{\CS}(x).
\end{align*}
For an infinite covering, $\md_{\CS}(x)$ may be empty,
in which case $M_{\CS}(x)=\varnothing$.

The covering also determines a partition by identifying objects
that belong to exactly the same blocks. The class of $x$ is
\begin{align*}
  P_x^{\CS}
  :=\{y\in W:\forall C\in\CS\,
  (x\in C\Longleftrightarrow y\in C)\}.
\end{align*}
Thus objects in $P_x^{\CS}$ are indistinguishable on the basis
of block membership. These classes need not belong to $\CS$,
but every block is a union of them:
$C=\bigcup_{x\in C}P_x^{\CS}$ for $C\in\CS$.

For $X\subseteq W$, its \emph{covering interior} and
\emph{inner boundary} are
\begin{align*}
  I_{\CS}(X)
   & :=\bigcup\{C\in\CS:C\subseteq X\},\notag \\
  B_X
   & :=X\setminus I_{\CS}(X).
\end{align*}
The interior is the part of $X$ supported by blocks contained
in $X$; the inner boundary is the remaining part.
The latter should be distinguished from the rough boundary
$\overline{\sigma}(X)\setminus\underline{\sigma}(X)$ associated
with a specified approximation pair.

When $\CS$ is clear from the context, we write $N(x)$,
$F(x)$, $\md(x)$, $M(x)$, $P_x$, and $I(X)$.

\subsection{Dual Covering Systems}\label{S:dual}

For each covering system $\sigma$, write $\underline{\sigma}$
and $\overline{\sigma}$ for its lower and upper operators.
The system is \emph{dual} if
\begin{align}
  \overline{\sigma}(X)
  =\bigl(\underline{\sigma}(X^c)\bigr)^c
  \qquad(X\subseteq W).
  \label{E:dualop}
\end{align}
It therefore suffices to specify the lower operator.
The lower approximation operators of the ten dual
covering systems under consideration can be expressed
as follows:
\begingroup
\allowdisplaybreaks[1]
\begin{align*}
  \underline{C_1}(X)
   & =\underline{P_3}(X)=\underline{C_{\mathrm{Gr}}}(X)
  =I_{\CS}(X),                                          \\
  \underline{C_2}(X)
   & =\{x\in W:N_{\CS}(x)\subseteq X\},                 \\
  \underline{C_3}(X)
   & =\{x\in W:\exists y\in N_{\CS}(x),\
  N_{\CS}(y)\subseteq X\},                              \\
  \underline{C_4}(X)
   & =\{x\in W:\forall y\in W\,
  (x\in N_{\CS}(y)\Rightarrow N_{\CS}(y)\subseteq X)\}, \\
  \underline{C_5}(X)
   & =\{x\in W:\forall y\in W\,
  (x\in N_{\CS}(y)\Rightarrow y\in X)\},                \\
  \underline{P_1}(X)
   & =\{x\in W:F_{\CS}(x)\subseteq X\},                 \\
  \underline{P_2}(X)
   & =\bigcup\{F_{\CS}(y):y\in W,\
  F_{\CS}(y)\subseteq X\},                              \\
  \underline{P_4}(X)
   & =\bigcup\{P_x^{\CS}:x\in W,\
  P_x^{\CS}\subseteq X\}.
\end{align*}
\endgroup

Note that the systems $C_1$, $P_3$, and $C_{\mathrm{Gr}}$,
though originally introduced using different constructions,
were subsequently shown to have identical lower and upper
approximation operators. We retain their original names
for comparison with the literature.

The above expressions also reveal certain structural
differences among the lower approximation operators.
While $\underline{P_2}$ is the covering interior
associated with the derived covering
$\{F_{\CS}(y):y\in W\}$, $\underline{P_4}$ is the
lower approximation associated with the induced partition.
Both operators are therefore contractive.
In contrast, $x\in\underline{C_3}(X)$ requires
the existence of some $y\in N_{\CS}(x)$ such that
$N_{\CS}(y)\subseteq X$, which need not imply
$x\in X$. Thus, $\underline{C_3}$ need not be
contractive.

The operators $\underline{C_3}$ and $\underline{P_2}$ admit
a common relational description. For a binary relation $R$
on $W$, let $R(x):=\{y\in W:xRy\}$ and define
\begin{align*}
  [R]X & :=\{x\in W:R(x)\subseteq X\},          \\
  \langle R\rangle X
       & :=\{x\in W:R(x)\cap X\ne\varnothing\}.
\end{align*}
Put
\begin{align}
  D_R(X) & :=\bigcup_{x\in X}R(x)=\langle R^{-1}\rangle X,
  \label{E:forwardimage}                                    \\
  B_R(X)
         & :=\langle R\rangle[R]X\notag                     \\
         & =\{x\in W:\exists y\in R(x),\ R(y)\subseteq X\}.
  \label{E:BRdef}
\end{align}

The following lemma identifies the representing relations and
shows that every relation of the corresponding kind arises
from a covering on the same universe. These representations
will be used in the axiomatization proofs. They rely on standard
covering--relation constructions
in~\cite[Definitions~2.7--2.8 and Lemma~2.1]{MC18}
and~\cite[Section~2]{JR15}.
Recall that a \emph{preorder} is a reflexive and transitive relation.

\begin{lemma}[Relational Representations of $C_3$ and $P_2$]
  \label{L:red}
  Let $W$ be a nonempty set.
  \begin{enumerate}
    \item For every covering $\CS$ of $W$, the relation
          $R_N$ defined by $xR_Ny\iff y\in N_{\CS}(x)$ is
          a preorder, and
          $\underline{C_3}(X)=B_{R_N}(X)$ for every
          $X\subseteq W$.
          Conversely, if $R$ is a preorder on $W$, then
          $\CS_R:=\{R(w):w\in W\}$ is a covering satisfying
          \begin{align}
            N_{\CS_R}(x)=R(x)\qquad(x\in W).
            \label{E:NCR}
          \end{align}

    \item For every covering $\CS$ of $W$, the relation
          $R_F$ defined by $xR_Fy\iff y\in F_{\CS}(x)$ is
          reflexive and symmetric, and
          $\underline{P_2}(X)=B_{R_F}(X)$ for every
          $X\subseteq W$.
          Conversely, if $R$ is a reflexive symmetric relation
          on $W$, then
          \begin{align}
            \mathcal D_R
            :=\{\{u,v\}:u,v\in W,\ uRv\}
            \label{E:DR}
          \end{align}
          is a covering satisfying
          $F_{\mathcal D_R}(x)=R(x)$ for every $x\in W$.
  \end{enumerate}
\end{lemma}

\begin{proof}
  For every covering $\CS$, $x\in N_{\CS}(x)$. If $y\in N_{\CS}(x)$, then every
  block containing $x$ contains $y$, so $N_{\CS}(y)\subseteq N_{\CS}(x)$. Hence
  $R_N$ is reflexive and transitive. The identity for $\underline{C_3}$ follows
  directly from its definition. Conversely, for a preorder $R$, each $R(x)$ contains
  $x$, so $\CS_R$ covers $W$. If $x\in R(w)$, then $R(x)\subseteq R(w)$ by
  transitivity. As $R(x)$ itself is a block containing $x$, the intersection of all
  such blocks is $R(x)$, giving~\eqref{E:NCR}.

 Since $\CS$ is a covering of $W$, every point belongs
 to some block of $\CS$, and hence $R_F$ is reflexive.
 Symmetry follows immediately from the definition of $R_F$. By symmetry, $x\in F_{\CS}(y)$ if and only if $y\in
    F_{\CS}(x)$; the identity for $\underline{P_2}$ follows. Conversely, for reflexive
  symmetric $R$, the family $\mathcal D_R$ is a covering since it contains all
  singleton sets. The points sharing a block with $x$ are precisely those in $R(x)$,
  as required.
\end{proof}

Both representations preserve the underlying universe and hence
finiteness. By Boolean duality, the corresponding upper operator is
\begin{align*}
  \bigl(B_R(X^c)\bigr)^c=[R]\langle R\rangle X.
\end{align*}

\subsection{Nondual Covering Systems}\label{S:nondual}

For nondual systems, the upper operator is specified separately
and is not, in general, the Boolean dual of the lower operator.
The six systems $C_-,C_@,C_+,C_*,C_\#,C_\%$ share the lower
approximation
\begin{align*}
  \underline{\sigma}(X)
   & :=I_{\CS}(X)
  \qquad
  (\sigma\in\{C_-,C_@,C_+,C_*,C_\#,C_\%\}),
\end{align*}
with upper operators given
by~\cite[Sections~2.2.2 and~2.2.4]{Dee17}:
\begingroup
\allowdisplaybreaks[1]
\begin{align}
  \overline{C_-}(X)
   & :=\bigcup_{x\in X}F_{\CS}(x),\notag                 \\
  \overline{C_@}(X)
   & :=I_{\CS}(X)\cup\bigcup_{x\in B_X}F_{\CS}(x),
  \label{E:Cminusat}                                     \\
  \overline{C_+}(X)
   & :=I_{\CS}(X)\cup\bigcup_{x\in B_X}N_{\CS}(x),
  \label{E:Cplus}                                        \\
  \overline{C_*}(X)
   & :=I_{\CS}(X)\cup\bigcup_{x\in B_X}M_{\CS}(x),\notag \\
  \overline{C_\#}(X)
   & :=\bigcup_{x\in X}M_{\CS}(x), \notag                \\
  \overline{C_\%}(X)
   & :=I_{\CS}(X)\cup
  \left(
  \bigcup_{x\in B_X}
  \ \bigcup_{y\in W\setminus F_{\CS}(x)}F_{\CS}(y)
  \right)^c.
  \label{E:percent}
\end{align}
\endgroup

The operator $\overline{C_-}$ collects the objects sharing
a block with some point of $X$. The operator $\overline{C_@}$
retains $I_{\CS}(X)$ and applies this construction only to
the inner boundary:
\begin{align*}
  \overline{C_@}(X)
  =I_{\CS}(X)\cup\overline{C_-}(B_X).
\end{align*}
The operators $\overline{C_+}$ and $\overline{C_*}$ use the
same pattern with $N_{\CS}(x)$ and $M_{\CS}(x)$, respectively,
whereas $\overline{C_\#}$ uses $M_{\CS}(x)$ for all $x\in X$.

Equation~\eqref{E:percent} follows the convention
of~\cite[Eq.~(2.55)]{Dee17}: if $B_X=\varnothing$, then
$\overline{C_\%}(X)=W$, including when $X=\varnothing$.
The modified convention in~\cite[Remark~4.6.5]{Dee17}
instead assigns $\overline{C_\%}(X)=X$ in this case.
The two conventions yield different modal validities;
neither is axiomatized here.

The seventh nondual system, $C_{\mathrm t}$, is defined
using the family of all unions of the sets $N_{\CS}(x)$:
\begin{align}
  \mathcal D_{\CS}
   & :=\left\{
  \bigcup_{x\in B}N_{\CS}(x):B\subseteq W
  \right\}, \label{E:1}                                    \\
  \underline{C_{\mathrm t}}(X)
   & :=\bigcup\{D\in\mathcal D_{\CS}:D\subseteq X\},\notag \\
  \overline{C_{\mathrm t}}(X)
   & :=\bigcap\{D\in\mathcal D_{\CS}:X\subseteq D\}.
  \label{E:ctpair}
\end{align}
The lower approximation is the union of the members of
$\mathcal D_{\CS}$ contained in $X$; the upper approximation
is the intersection of those containing $X$.
Since $W\in\mathcal D_{\CS}$, the latter family is nonempty.
Unlike the six preceding systems, the lower operator of
$C_{\mathrm t}$ need not coincide with $I_{\CS}$.

\section{Modal Logics for Covering Systems}
\label{S:semantics}

In this section, we introduce the modal languages and
their semantics for covering systems, define the
associated modal logics, and review the axiomatizations
available in the literature. We also establish some
results on bounded morphisms that will be used in
the subsequent sections.

\subsection{Languages and Covering Semantics}\label{S:languages}

Let $\mathsf{Prop}$ be a countably infinite set of
propositional variables. The \emph{bimodal language} $\Lang$
is generated by
\begin{align*}
  \alpha ::= \top \mid p \mid \neg\alpha
  \mid (\alpha\land\alpha)
  \mid \lo\alpha \mid \td\alpha
  \qquad(p\in\mathsf{Prop}),
\end{align*}
with the usual Boolean abbreviations. We write
$\lod\alpha:=\neg\lo\neg\alpha$ and
$\tu\alpha:=\neg\td\neg\alpha$ for the Boolean
duals of $\lo$ and $\td$, respectively.

We denote by $\Langb$ and $\Langu$ the one-modal
fragments of $\Lang$ in which the sole modalities
are $\lo$ and $\tu$, respectively. 

For dual covering systems, we use $\Langb$, with
$\lo$ and $\lod$ representing the lower and upper
approximations, respectively. For nondual covering
systems, we use $\Lang$, with $\lo$ and $\td$
representing the lower and upper approximations,
respectively. The fragment $\Langu$ is used to
study the logic of the Boolean dual of the upper
modality in nondual covering systems.

\begin{definition}[Covering model]\label{D:covmodel}
  A \emph{covering model} is a triple
  $\mathfrak M=(W,\CS,V)$, where $(W,\CS)$ is a covering
  space and $V:\mathsf{Prop}\to\wp(W)$ is a valuation.
\end{definition}

\begin{definition}[Covering semantics]\label{D:truthset}
  Let $\mathfrak M=(W,\CS,V)$ be a covering model and
  $\sigma$ a covering system.
  For a formula $\alpha$ in the language appropriate to
  $\sigma$, write $\truth{\alpha}_{\mathfrak M}^{\sigma}$
  for its truth set.
  Suppressing the model and system from the notation,
  the Boolean and lower-modal clauses are
  \begin{align*}
     & \truth{\top} :=W,                                           &  & \\
     & \truth{p} :=V(p)\qquad(p\in\mathsf{Prop}),                  &  & \\
     & \truth{\neg\alpha} :=\truth{\alpha}^{c},                    &  & \\
     & \truth{\alpha\land\beta} :=\truth{\alpha}\cap\truth{\beta}, &  & \\
     & \truth{\lo\alpha}:=\underline{\sigma}(\truth{\alpha}).      &  &
  \end{align*}
  For a nondual system, we additionally put
  \begin{align*}
    \truth{\td\alpha}
    :=\overline{\sigma}(\truth{\alpha}).
  \end{align*}
  We write  $\mathfrak M,x\models_\sigma\alpha$ if
  $x\in\truth{\alpha}_{\mathfrak M}^{\sigma}$.
\end{definition}

For a dual system, the definition of $\lod$ and Boolean
duality give
\begin{align*}
  \truth{\lod\alpha}_{\mathfrak M}^{\sigma}
  =\overline{\sigma}
  \bigl(\truth{\alpha}_{\mathfrak M}^{\sigma}\bigr).
\end{align*}
Thus both kinds of covering systems are interpreted through
their approximation pairs, with the choice of language
reflecting whether the upper operator is a Boolean dual.

A formula $\alpha$ is \emph{valid} in $\mathfrak M$ under
$\sigma$ semantics, written $\mathfrak M\models_\sigma\alpha$,
if $\truth{\alpha}_{\mathfrak M}^{\sigma}=W$.
We write $\models_\sigma\alpha$ if $\alpha$ is valid
in every covering model under $\sigma$ semantics.

For a set of formulas $\Gamma$, we write
$\mathfrak M,x\models_\sigma\Gamma$ if
$\mathfrak M,x\models_\sigma\gamma$ for every
$\gamma\in\Gamma$.
The set $\Gamma$ is \emph{satisfiable} in $\mathfrak M$
under $\sigma$ semantics if there exists $x\in W$ such
that $\mathfrak M,x\models_\sigma\Gamma$.

For a class $\mathfrak C$ of covering spaces, we write
$\Gamma\semcon{\sigma}{\mathfrak C}\alpha$ if, for every
covering model $\mathfrak M=(W,\CS,V)$ with
$(W,\CS)\in\mathfrak C$ and every $x\in W$,
\begin{align*}
  \mathfrak M,x\models_\sigma\Gamma
  \quad\Longrightarrow\quad
  \mathfrak M,x\models_\sigma\alpha.
\end{align*}
When $\mathfrak C$ is the class of all covering spaces,
we write simply $\Gamma\models_\sigma\alpha$.

We adopt analogous notational conventions for Kripke
semantics, using $\mathrm K$ in place of $\sigma$.
For any class $\mathfrak C$ of Kripke frames,
we write $\semcon{\mathrm K}{\mathfrak C}$
for local semantic consequence over $\mathfrak C$.

For a covering system $\sigma$, we denote by
$\operatorname{Log}(\sigma)$ the set of all formulas
valid under $\sigma$ semantics, in the language
$\Langb$ if $\sigma$ is dual and in $\Lang$ if
$\sigma$ is nondual.

\subsection{Relevant Modal Systems}\label{S:modalsystems}

All deductive systems contain all instances of classical
propositional tautologies and admit modus ponens.
All axiom schemes range over formulas of the relevant language.
We recall some standard modal axiom schemes and
inference rules that will be used in the subsequent
sections.

\subsection*{Axiom schemes}
\begingroup
\allowdisplaybreaks[1]
\begin{align}
   & \lo(\alpha\land\beta)\rightarrow
  (\lo\alpha\land\lo\beta)
  \tag{M$_\square$}\label{Ax:1}             \\
   & \lo\top
  \tag{N$_\square$}\label{Ax:2}             \\
   & \lo(\alpha\rightarrow\beta)\rightarrow
  (\lo\alpha\rightarrow\lo\beta)
  \tag{K$_\square$}\label{Ax:3}             \\
   & \lo\alpha\rightarrow\alpha
  \tag{T$_\square$}\label{Ax:4}             \\
   & \lo\alpha\rightarrow\lo\lo\alpha
  \tag{4$_\square$}\label{Ax:5}             \\
   & \alpha\rightarrow\lo\lod\alpha
  \tag{B$_\square$}\label{Ax:6}             \\
   & \lod\alpha\rightarrow\lo\lod\alpha
  \tag{5$_\square$}\label{Ax:7}             \\
   & \lo\alpha\rightarrow\lod\alpha.
  \tag{D$_\square$}\label{Ax:KDBD}
\end{align}
\endgroup

\subsection*{Inference rules}
\begin{align*}
  (\mathrm{MP})\quad            &
  \frac{\alpha\qquad\alpha\rightarrow\beta}{\beta},
                                &
  (\mathrm{RE}_{\square})\quad  &
  \frac{\alpha\leftrightarrow\beta}
  {\lo\alpha\leftrightarrow\lo\beta},
  \\[1ex]
  (\mathrm{RM}_{\square})\quad  &
  \frac{\alpha\rightarrow\beta}
  {\lo\alpha\rightarrow\lo\beta},
                                &
  (\mathrm{Nec}_{\square})\quad &
  \frac{\alpha}{\lo\alpha}.
\end{align*}
For any unary modality $\mu$, the notation T$_\mu$
denotes the scheme obtained from~\eqref{Ax:4} by replacing
$\square$ with $\mu$. The same convention applies to the other axiom schemes and
modal inference rules, with $\lod$ replaced by the Boolean dual of $\mu$ when it
occurs in a scheme.

Let $\mathrm E$ be the smallest system in $\Langb$
containing all instances of classical
propositional tautologies and admitting MP and
$\mathrm{RE}_{\square}$. Define
\begin{align*}
  \mathrm{EM}
             & :=\mathrm E+\eqref{Ax:1},    \\
  \mathrm{EMN}
             & :=\mathrm{EM}+\eqref{Ax:2},  \\
  \mathrm{K} & :=\mathrm{EMN}+\eqref{Ax:3}.
\end{align*}
The system $\mathrm{EM}$, also denoted by $\mathrm{M}$ in the
literature, is the smallest monotonic modal logic.
Rule RM is derivable in $\mathrm{EM}$, and Nec is
derivable in $\mathrm{EMN}$.
Consequently, the displayed definition of K is equivalent
to its usual presentation by classical propositional
tautologies, scheme~\eqref{Ax:3}, (MP), and (Nec$_\square$).

The normal extensions needed here are
\begin{align*}
  \mathrm{S4}  & :=\mathrm{K}+\eqref{Ax:4}+\eqref{Ax:5},             \\
  \mathrm{KTB} & :=\mathrm{K}+\eqref{Ax:4}+\eqref{Ax:6},             \\
  \mathrm{KDB} & :=\mathrm{K}+\eqref{Ax:KDBD}+\eqref{Ax:6},          \\
  \mathrm{S5}  & :=\mathrm{K}+\eqref{Ax:4}+\eqref{Ax:7}              \\
               & =\mathrm{K}+\eqref{Ax:4}+\eqref{Ax:5}+\eqref{Ax:6},
\end{align*}
Their standard relational semantics are based on
preorders, reflexive symmetric relations, serial
symmetric relations, and equivalence relations,
respectively. Recall that a binary relation $R$ on
$W$ is serial if $R(x)\ne\varnothing$ for every
$x\in W$.
We refer to the corresponding frames as
$\mathrm{S4}$-, $\mathrm{KTB}$-, $\mathrm{KDB}$-,
and $\mathrm{S5}$-frames, and also use $\mathrm{S4}$,
$\mathrm{KTB}$, $\mathrm{KDB}$, and $\mathrm{S5}$
to denote the corresponding classes of frames.
We use the standard soundness, strong completeness,
finite-model property, and decidability results for
these systems~\cite{Che80,BdRV01}.

Let $\mathrm E_2$ be the smallest bimodal system containing
all instances of classical propositional
tautologies and admitting (MP) and (RE) for each of the primitive
modalities $\square$ and $\td$.

\begin{definition}[Common Lower Approximation System]
  \label{D:core}
  The bimodal system $\Hc$ and its one-modal version
  $\Hc^\square$ are
  \begin{align*}
    \Hc
     & :=\mathrm E_2
    +\eqref{Ax:1}+\eqref{Ax:2}
    +\eqref{Ax:4}+\eqref{Ax:5},                  \\
    \Hc^\square
     & :=\mathrm{EMN}+\eqref{Ax:4}+\eqref{Ax:5}.
  \end{align*}
\end{definition}

The system $\Hc$ captures the common lower approximation
$I_{\CS}$. Its extensions for $C_-$, $C_@$ and $C_+$
add axioms governing the upper operator and its interaction
with the lower operator.

Theorems of a Hilbert system $H$ are defined in the usual way.
We write $\vdash_H\alpha$ if $\alpha$ is a theorem of $H$.  We write
$\MCS_H$ for the set of all $H$-maximal consistent sets, and
$\widehat\alpha:=\{\Delta\in\MCS_H:\alpha\in\Delta\}$ when $H$ is clear from the
context. We define derivability from premises by
\begin{align}
  \Gamma\vdash_H\alpha
  \quad\Longleftrightarrow\quad
  \vdash_H\bigl(\bigwedge\Gamma_0\rightarrow\alpha\bigr)
  \text{ for some finite }\Gamma_0\subseteq\Gamma,
  \label{E:locderiv}
\end{align}
where $\bigwedge\varnothing:=\top$. A set $\Gamma$ is $H$-consistent if
$\Gamma\nvdash_H\bot$. We use the standard fact that every consistent set extends
to a maximal consistent set.

We record elementary consequences of the common lower approximation systems.

\begin{lemma}\label{L:corederiv}
  Let $H\in\{\Hc,\Hc^\square\}$, with formulas taken
  from its underlying language.
  \begin{enumerate}
    \item The rules $\mathrm{RM}_{\square}$ and
          $\mathrm{Nec}_{\square}$ are derivable in $H$.
    \item For all formulas $\chi$ and $\psi$,
          \begin{align*}
             & \vdash_H\lod\top,
            \qquad
            \vdash_H\neg\lo(\chi\land\psi\land\neg\lo\psi).
          \end{align*}
  \end{enumerate}
\end{lemma}

\begin{proof}
  The first claim follows from the derivability of RM
  in $\mathrm{EM}$ and Nec in $\mathrm{EMN}$.
  Scheme~\eqref{Ax:4} gives $\vdash_H\neg\lo\bot$,
  equivalently $\vdash_H\lod\top$.
  For the remaining formula, monotonicity gives
  \begin{align*}
     & \vdash_H
    \lo(\chi\land\psi\land\neg\lo\psi)
    \rightarrow(\lo\psi\land\lo\neg\lo\psi).
  \end{align*}
  By~\eqref{Ax:4}, the consequent implies
  $\lo\psi\land\neg\lo\psi$, yielding the result.
\end{proof}

\subsection{Axiomatizations in the Literature}\label{S:knownaxioms}

Table~\ref{Tab:prior} summarizes the previously established
axiomatizations for the covering systems considered here. Each of the listed deductive systems axiomatizes the
set of formulas valid under the corresponding covering
semantics.

\begin{table}[htbp]
  \centering
  \caption{Previously established covering logics.}
  \label{Tab:prior}
  \small
  \renewcommand{\arraystretch}{1.15}
  \begin{tabular}{@{}llll@{}}
    \toprule
    Covering systems                         & Deductive system            & Presentation
                                             & Reference                                  \\ \midrule
    $C_2,\ C_5$                              & $\mathrm{S4}$               &
    $\mathrm{K}+\eqref{Ax:4}+\eqref{Ax:5}$   & \cite{MC16}                                \\
    $P_1,\ C_4$                              & $\mathrm{KTB}$              &
    $\mathrm{K}+\eqref{Ax:4}+\eqref{Ax:6}$   & \cite{MC16}                                \\
    $P_4$                                    & $\mathrm{S5}$               &
    $\mathrm{K}+\eqref{Ax:4}+\eqref{Ax:7}$   & \cite{PKC21}                               \\
    $C_1,\ P_3,\ C_{\mathrm{Gr}}$            & $\Hc^\square$               &
    $\mathrm{EMN}+\eqref{Ax:4}+\eqref{Ax:5}$ & \cite{PKC21}                               \\
    $C_{\mathrm t}$                          & $\mathsf H_{C_{\mathrm t}}$ & See below
                                             & \cite{Dut16}                               \\ \bottomrule
  \end{tabular}
\end{table}

Among the nondual covering systems considered in this
article, a modal axiomatization of $C_{\mathrm t}$
has already been obtained in~\cite{Dut16}.
We recall an equivalent presentation of the deductive
system.

Let $\mathsf H_{C_{\mathrm t}}$ be the deductive system
obtained by extending $\mathrm E_2$ with the axiom
schemes and inference rules of $\mathrm{S4}$ for
each of the modalities $\lo$ and $\tu$, together
with the following interaction axiom schemes,
analogous to the converse axioms of tense logic:
\begin{align}
	& \alpha\rightarrow\lo\td\alpha
	\tag{I$_1$}\label{Ax:8}\\
	& \td\lo\alpha\rightarrow\alpha.
	\tag{I$_2$}\label{Ax:9}
\end{align}
The interaction schemes in the presentation
given in~\cite{Dut16} are, in our notation,
\begin{align*}
	& \td\lo\alpha\rightarrow\lo\alpha,\\
	& \td\alpha\rightarrow\lo\td\alpha.
\end{align*}
In the presence of $\mathrm{S4}$ for both modalities,
these two schemes are equivalent to the pair of
schemes~\eqref{Ax:8} and~\eqref{Ax:9}.
The deductive system $\mathsf H_{C_{\mathrm t}}$ is
sound and complete with respect to $C_{\mathrm t}$
semantics.

The results recalled above do not provide axiomatizations
for the dual systems $P_2,C_3$ or the nondual systems
$C_*,C_-,C_\#,C_@,C_+,C_\%$.
In this article, we develop deductive systems for $P_2$
and $C_3$ in the basic modal language $\Langb$, and for
$C_-,C_@$ and $C_+$ in the bimodal language $\Lang$,
and prove their soundness and strong completeness
with respect to the corresponding covering semantics.

\subsection{Bounded Morphisms}\label{S:bm}

We introduce a notion of bounded morphism for structures
equipped with pairs of set operators. This notion applies
in particular to covering spaces under different covering
semantics and enables us to transfer satisfiability between
covering models and auxiliary models.

Let $W$ be a nonempty set and let
$L_W,G_W:\wp(W)\to\wp(W)$ be two set operators.
Given a valuation $V$ on $W$, formulas of $\Lang$ are
interpreted in the model
$\mathfrak M=(W,L_W,G_W,V)$ as in
Definition~\ref{D:truthset}, with $\lo$ and $\td$
interpreted by $L_W$ and $G_W$, respectively.
The truth set of a formula $\alpha$ in $\mathfrak M$
is denoted by $\truth{\alpha}_{\mathfrak M}$.
For formulas of $\Langb$, only the operator $L_W$
is relevant.

In particular, a covering space under $\sigma$
semantics determines a structure of the form
$(W,L_W,G_W)$ by taking $L_W=\underline{\sigma}$
and $G_W=\overline{\sigma}$, where the approximation
operators are defined with respect to the given
covering. For covering models, we retain the notation
$\truth{\alpha}_{\mathfrak M}^{\sigma}$.

\begin{definition}[Bounded Morphism]\label{D:bm}
	A map $f:U\to W$ is a \emph{bounded morphism}
	from $(U,L_U,G_U)$ to $(W,L_W,G_W)$ if, for
	every $X\subseteq W$,
	\begin{align}
		L_U(f^{-1}[X])
		&=f^{-1}[L_W(X)],\label{E:bm}\\
		G_U(f^{-1}[X])
		&=f^{-1}[G_W(X)].\label{E:bmupper}
	\end{align}
	Such a map is a bounded morphism from the model
	$(U,L_U,G_U,V')$ to the model $(W,L_W,G_W,V)$
	if, in addition, $V'(p)=f^{-1}[V(p)]$ for every
	$p\in\mathsf{Prop}$.
\end{definition}

Given two covering spaces $(U,\mathcal D)$ and
$(W,\mathcal A)$ and two covering systems $\sigma$
and $\rho$, we say that a map $f:U\to W$ is a
bounded morphism from $(U,\mathcal D)$ under
$\sigma$ semantics to $(W,\mathcal A)$ under
$\rho$ semantics if it is a bounded morphism from
$(U,\underline{\sigma},\overline{\sigma})$ to
$(W,\underline{\rho},\overline{\rho})$, where the
approximation operators are defined with respect to
$\mathcal D$ and $\mathcal A$, respectively.

Note that when both pairs of operators are Boolean
duals, condition~\eqref{E:bmupper} follows
from~\eqref{E:bm}, since inverse images preserve
complements. Moreover, every bounded morphism between
structures can be extended to a bounded morphism
between models by taking the inverse image of the
valuation on the target structure.

\begin{lemma}[Preservation of Truth and Satisfiability]
	\label{L:bmtruth}
	Let $f:\mathfrak N\to\mathfrak M$ be a bounded
	morphism between models based on structures
	equipped with pairs of set operators. Then, for
	every $\alpha\in\Lang$,
	\begin{align}
		\truth{\alpha}_{\mathfrak N}
		=f^{-1}[\truth{\alpha}_{\mathfrak M}].
		\label{E:bmtruth}
	\end{align}
	If $f$ is surjective, a set $\Gamma\subseteq\Lang$
	is satisfiable in $\mathfrak N$ if and only if it
	is satisfiable in $\mathfrak M$.
\end{lemma}

\begin{proof}
	We establish~\eqref{E:bmtruth} by induction on
	the structure of $\alpha$. The atomic case follows
	from the valuation condition, and the cases of
	$\top$ and the Boolean connectives follow from
	the properties of inverse images. For the lower
	modality, the induction hypothesis
	and~\eqref{E:bm} give
	\begin{align*}
		\truth{\lo\alpha}_{\mathfrak N}
		&=L_U(f^{-1}[\truth{\alpha}_{\mathfrak M}])\\
		&=f^{-1}[L_W(\truth{\alpha}_{\mathfrak M})]\\
		&=f^{-1}[\truth{\lo\alpha}_{\mathfrak M}].
	\end{align*}
	The case of $\td$ is analogous,
	using~\eqref{E:bmupper}.
	
	By~\eqref{E:bmtruth}, every set of formulas
	satisfied at $y\in U$ in $\mathfrak N$ is
	satisfied at $f(y)$ in $\mathfrak M$.
	Conversely, suppose $\Gamma$ is satisfied at
	$x\in W$ in $\mathfrak M$ and $f$ is surjective.
	Choose $y\in U$ such that $f(y)=x$.
	Then~\eqref{E:bmtruth} ensures that every formula
	in $\Gamma$ is satisfied at $y$ in $\mathfrak N$.
	
	For $\Langb$, the same argument applies without
	invoking~\eqref{E:bmupper}.
\end{proof}

For covering models, Lemma~\ref{L:bmtruth} applies
to $\Langb$ under any pair of covering semantics,
and to $\Lang$ when both covering systems are nondual.
In these cases, the truth sets in~\eqref{E:bmtruth}
are written with the corresponding semantics
superscripts.

\section{Modal Logic for the Dual System
  \texorpdfstring{$P_2$}{P2}}\label{S:P2}

The aim of this section is to establish the following
soundness and strong completeness result for $P_2$.

\begin{theorem}[Soundness and Strong Completeness]
	\label{T:P2}
	For every $\Gamma\cup\{\varphi\}\subseteq\Langb$,
	\begin{align*}
		\Gamma\vdash_{\Hc^\square}\varphi
		\quad\Longleftrightarrow\quad
		\Gamma\models_{P_2}\varphi.
	\end{align*}
	In particular,
	\begin{align*}
		\operatorname{Log}(P_2)
		=\operatorname{Log}(C_1)
		=\operatorname{Log}(P_3)
		=\operatorname{Log}(C_{\mathrm{Gr}}).
	\end{align*}
\end{theorem}

The proof proceeds by transferring satisfiability
from $C_1$ semantics to $P_2$ semantics using
Lemma~\ref{L:bmtruth}. To this end, the following
theorem establishes that every covering space under
$C_1$ semantics is a bounded morphic image of a
covering space under $P_2$ semantics.

\begin{theorem}[Bounded Morphic Representation of $C_1$ by $P_2$]
  \label{T:P2rep}
  For every covering space $(W,\mathcal A)$, there exist
  a covering space $(U,\mathcal D)$ and a surjective
  bounded morphism $f:U\to W$ from
  $(U,\mathcal D)$ under $P_2$ semantics to
  $(W,\mathcal A)$ under $C_1$ semantics.
  In particular,
  \begin{align}
    \underline{P_2}(f^{-1}[X])
    =f^{-1}[I_{\mathcal A}(X)]
    \qquad(X\subseteq W),
    \label{E:P2pullback}
  \end{align}
  where $\underline{P_2}$ is computed on $(U,\mathcal D)$.
  If $W$ is finite, $(U,\mathcal D)$ can also be
  chosen finite.
\end{theorem}

\begin{proof}
  Define the new universe by
  \begin{align*}
    U:=\{(x,S)\in W\times\mathcal A:x\in S\}.
  \end{align*}
  For each $x\in W$ and $S\in\mathcal A$, put
  \begin{align*}
    E_x        & :=\{(x,T):T\in\mathcal A,\ x\in T\},
    \notag                                            \\
    G_S        & :=\{(y,S):y\in S\},
    \notag                                            \\
    \mathcal D & :=\{E_x:x\in W\}
    \cup\{G_S:S\in\mathcal A\}.
  \end{align*}
  Thus $E_x$ consists of the pairs in $U$ with first
  coordinate $x$, while $G_S$ consists of those with
  second coordinate $S$.
  Each $E_x$ is nonempty because $\mathcal A$ covers $W$,
  and each $G_S$ is nonempty because $S\ne\varnothing$.
  Every $(x,S)\in U$ belongs to $E_x$, so $\mathcal D$
  covers $U$.

  Define $f:U\to W$ by $f(x,S):=x$.
  The map is surjective because $\mathcal A$ covers $W$.
  The blocks of $\mathcal D$ containing $(x,S)$ are
  precisely $E_x$ and $G_S$. Therefore,
  \begin{align}
     & F_{\mathcal D}((x,S))=E_x\cup G_S,\notag \\
     & f[F_{\mathcal D}((x,S))]=S.
    \label{E:incfriend}
  \end{align}
  The second equality follows from
  $f[E_x]=\{x\}$, $f[G_S]=S$, and $x\in S$.

  We verify~\eqref{E:P2pullback}.
  Fix $X\subseteq W$ and $(x,S)\in U$.
  Suppose first that
  $(x,S)\in\underline{P_2}(f^{-1}[X])$.
  There is a point $(y,T)\in U$ such that
  \begin{align*}
    (x,S)\in F_{\mathcal D}((y,T))
    \subseteq f^{-1}[X].
  \end{align*}
  Taking images under $f$ and using~\eqref{E:incfriend}
  gives $x\in T\subseteq X$.
  Since $T\in\mathcal A$, we obtain
  $x\in I_{\mathcal A}(X)$, and hence
  $(x,S)\in f^{-1}[I_{\mathcal A}(X)]$.

  Conversely, suppose that
  $(x,S)\in f^{-1}[I_{\mathcal A}(X)]$.
  Then $x\in I_{\mathcal A}(X)$, so there is
  $T\in\mathcal A$ with $x\in T\subseteq X$.
  The point $(x,T)$ belongs to $U$, and both
  $(x,S)$ and $(x,T)$ belong to $E_x$. Hence
  \begin{align*}
    (x,S)\in E_x\subseteq F_{\mathcal D}((x,T)).
  \end{align*}
  Moreover, $f[F_{\mathcal D}((x,T))]=T\subseteq X$,
  so $F_{\mathcal D}((x,T))\subseteq f^{-1}[X]$.
  By the definition of $\underline{P_2}$,
  $(x,S)\in\underline{P_2}(f^{-1}[X])$.
  This establishes~\eqref{E:P2pullback}.

  Since $P_2$ and $C_1$ are dual systems, the corresponding
  identity for their upper operators follows from
  preservation of complements by inverse images.
  Thus $f$ is a surjective bounded morphism.

  Finally, if $W$ is finite, then
  $\mathcal A\subseteq\wp(W)$ is finite, and hence
  so are $U$ and $\mathcal D$.
\end{proof}

To complete the argument, we use the deductive system
for $C_1$ semantics obtained in~\cite{PKC21}.
Although the completeness theorem therein is stated
for formula validity, strong completeness follows
immediately from the corresponding truth lemma
\cite[Truth Lemma~11]{PKC21}.
We thus have the following result.

\begin{lemma}\label{L:corecomp}
  For every $\Gamma\cup\{\varphi\}\subseteq\Langb$,
  \begin{align*}
    \Gamma\vdash_{\Hc^\square}\varphi
    \quad\Longleftrightarrow\quad
    \Gamma\models_{C_1}\varphi.
  \end{align*}
\end{lemma}

We now combine this result with the bounded morphic
representation to prove Theorem~\ref{T:P2}.

\begin{proof}[Proof of Theorem~\ref{T:P2}]
  For soundness, let $(W,\CS)$ be a covering space and put
  $\mathcal F:=\{F_{\CS}(x):x\in W\}$.
  Since $x\in F_{\CS}(x)$ for every $x\in W$,
  $\mathcal F$ is a covering of $W$.
  By definition,
  \begin{align*}
    \underline{P_2}(X)
     & =\bigcup\{F_{\CS}(x):x\in W,\
    F_{\CS}(x)\subseteq X\}          \\
     & =I_{\mathcal F}(X)
    \qquad(X\subseteq W).
  \end{align*}
  Thus the identity map on $W$ is a bounded morphism
  from $(W,\CS)$ under $P_2$ semantics to
  $(W,\mathcal F)$ under $C_1$ semantics.
  Using the same valuation on both spaces,
  Lemma~\ref{L:bmtruth} gives agreement on all formulas
  of $\Langb$.
  The soundness direction therefore follows from
  Lemma~\ref{L:corecomp}.

  For strong completeness, suppose that
  $\Gamma\nvdash_{\Hc^\square}\varphi$.
  By Lemma~\ref{L:corecomp}, there is a covering model
  $\mathfrak M=(W,\mathcal A,V)$ in which
  $\Gamma\cup\{\neg\varphi\}$ is satisfiable under
  $C_1$ semantics.

  By Theorem~\ref{T:P2rep}, there exist a covering space
  $(U,\mathcal D)$ and a surjective bounded morphism
  $f:U\to W$ from $(U,\mathcal D)$ under $P_2$ semantics
  to $(W,\mathcal A)$ under $C_1$ semantics.
  Define $\mathfrak N:=(U,\mathcal D,V')$ by
  $V'(p):=f^{-1}[V(p)]$.
  Then $f:\mathfrak N\to\mathfrak M$ is a surjective
  bounded morphism between the corresponding models.
  By Lemma~\ref{L:bmtruth},
  $\Gamma\cup\{\neg\varphi\}$ is satisfiable in
  $\mathfrak N$ under $P_2$ semantics.
  Hence $\Gamma\not\models_{P_2}\varphi$,
  proving strong completeness.

  The stated equalities of logics follow from the
  axiomatizations of $C_1$, $P_3$, and $C_{\mathrm{Gr}}$
  established in~\cite{PKC21}, since all three systems
  are axiomatized by $\Hc^\square$.
\end{proof}

\subsection{Relational Translation and Decidability}
\label{S:P2KTB}

Using the relational representation established in
Lemma~\ref{L:red}, we obtain an alternative deductive
characterization of $\operatorname{Log}(P_2)$ in terms
of the normal modal system $\mathrm{KTB}$.

Define the translation $\tau:\Langb\to\Langb$,
which fixes propositional variables and $\top$,
commutes with the Boolean connectives, and satisfies
\begin{align}
	\tau(\lo\alpha):=\lod\lo\tau(\alpha).
	\label{E:dualtranslation}
\end{align}
For $\Gamma\subseteq\Langb$, we write
$\tau[\Gamma]:=\{\tau(\gamma):\gamma\in\Gamma\}$.
By interpreting the translated formulas under Kripke
semantics, we obtain the following result.

\begin{proposition}\label{P:P2KTB}
  For every $\Gamma\cup\{\varphi\}\subseteq\Langb$,
  \begin{align*}
    \Gamma\vdash_{\Hc^\square}\varphi
    \quad\Longleftrightarrow\quad
    \Gamma\models_{P_2}\varphi
    \quad\Longleftrightarrow\quad
    \tau[\Gamma]\vdash_{\mathrm{KTB}}\tau(\varphi).
  \end{align*}
\end{proposition}

\begin{proof}
  The first equivalence follows from Theorem~\ref{T:P2}.
  By the soundness and strong completeness of $\mathrm{KTB}$,
  it suffices, for the second equivalence, to show that
  \begin{align*}
    \Gamma\models_{P_2}\varphi
    \quad\Longleftrightarrow\quad
    \tau[\Gamma]\semcon{\mathrm K}{\mathrm{KTB}}
    \tau(\varphi).
  \end{align*}

  Let $\mathfrak M=(W,\CS,V)$ be a covering model, and
  consider the Kripke model
  \[
    \mathfrak N=(W,R_F,V).
  \]
  By Lemma~\ref{L:red}, $R_F$ is reflexive and
  symmetric. Using the relational representation
  of $\underline{P_2}$ given in that lemma,
  induction on the structure of $\alpha$ yields
  \begin{align}
    \truth{\alpha}_{\mathfrak M}^{P_2}
    =\truth{\tau(\alpha)}_{\mathfrak N}^{\mathrm K}
    \qquad(\alpha\in\Langb).
    \label{E:P2translationtruth}
  \end{align}
  Conversely, by Lemma~\ref{L:red}, for every Kripke
  model $\mathfrak N=(W,R,V)$ based on a
  $\mathrm{KTB}$-frame, there exists a covering
  model $\mathfrak M=(W,\CS,V)$ satisfying
  \eqref{E:P2translationtruth}.
  The second equivalence follows from these
  two observations.
\end{proof}

\begin{corollary}\label{Cor:P2FMP}
  $\operatorname{Log}(P_2)$ has the finite-model
  property and is decidable.
\end{corollary}

\begin{proof}
  By Lemma~\ref{L:red} and~\eqref{E:P2translationtruth},
  the finite-model property of $\mathrm{KTB}$ carries
  over to $\operatorname{Log}(P_2)$.
  Decidability follows from Proposition~\ref{P:P2KTB},
  since $\tau$ is computable and $\mathrm{KTB}$
  is decidable.
\end{proof}

\section{Modal Logic for the Dual System
  \texorpdfstring{$C_3$}{C3}}\label{S:C3}

In this section, we introduce a deductive system for
$C_3$ semantics and establish its soundness and
strong completeness.
For soundness, we use the preorder representation
in Lemma~\ref{L:red}.
For strong completeness, we use auxiliary Kripke models
provided by the strong completeness of $\mathrm{S5}$
to construct covering countermodels for $C_3$.
We also give an equivalent axiomatization using
$\mathrm{S5}$ theoremhood and compare the logic of
$C_3$ with those of $P_2$ and $P_3$.

\subsection{Deductive System for \texorpdfstring{$C_3$}{C3}}
\label{S:C3axioms}

\begin{definition}\label{D:HC3}
  The system $\HC$ in $\Langb$ contains all instances of classical propositional tautologies,
  axiom~\eqref{Ax:2}, and the following five axiom schemes:
  \begin{align}
     & \neg\lo\bot
    \tag{D$_\square^0$}\label{Ax:10}                          \\
     & \lo\alpha\rightarrow\lo(\alpha\land\lo\alpha)
    \tag{4$_\square^+$}\label{Ax:11}                       \\
     & (\lo\alpha\land\neg\lo\beta)
    \rightarrow\lo(\alpha\land\neg\lo\beta)
    \tag{Neg-Pull}\label{Ax:12}                      \\
     & \lo\gamma\rightarrow
    \lo\bigl(\gamma\land
      (\lo(\varphi\rightarrow\psi)
      \rightarrow(\lo\varphi\rightarrow\lo\psi))\bigr)
    \tag{Box-K}\label{Ax:13}                         \\
     & \lo\gamma\rightarrow
    \lo\bigl(\gamma\land(\lo\varphi\rightarrow\varphi)\bigr).
    \tag{Box-T}\label{Ax:14}
  \end{align}
  The inference rules are MP and $\mathrm{RM}_{\square}$.
\end{definition}
In the presence of axiom~\eqref{Ax:2},
axiom~\eqref{Ax:10} is equivalent to the instance
$\alpha=\top$ of the standard axiom scheme
\eqref{Ax:KDBD}. Semantically, it requires that the
lower approximation of the empty set be empty.
Scheme~\eqref{Ax:11} is a variant of the positive
introspection scheme~\eqref{Ax:5}, obtained by replacing
its consequent $\lo\lo\alpha$ with
$\lo(\alpha\land\lo\alpha)$.
In the presence of axiom~\eqref{Ax:14} and the rule
$\mathrm{RM}_{\square}$, the two schemes are equivalent.
Indeed, applying $\mathrm{RM}_{\square}$ to the tautology
$(\alpha\land\lo\alpha)\rightarrow\lo\alpha$
shows that~\eqref{Ax:11} entails~\eqref{Ax:5}.
Conversely, taking $\gamma=\lo\alpha$ and
$\varphi=\alpha$ in~\eqref{Ax:14} and applying
$\mathrm{RM}_{\square}$, we obtain
\[
\lo\lo\alpha\rightarrow\lo(\alpha\land\lo\alpha),
\]
which, together with~\eqref{Ax:5}, yields~\eqref{Ax:11}.
We adopt the formulation in~\eqref{Ax:11} for its
convenience in the subsequent completeness proof.
Scheme~\eqref{Ax:12} allows us to infer
$\lo(\alpha\land\neg\lo\beta)$ from
$\lo\alpha$ and $\neg\lo\beta$.

Schemes~\eqref{Ax:13} and~\eqref{Ax:14} allow us to infer
$\lo(\gamma\land\theta)$ from $\lo\gamma$, where $\theta$
is an instance of $(K_\square)$ or $(T_\square)$,
respectively.
The unboxed schemes $(K_\square)$ and $(T_\square)$
are not valid for $C_3$-semantics.

Our principal result is the following.

\begin{theorem}[Soundness and Strong Completeness]
  \label{T:C3}
  For every $\Gamma\cup\{\varphi\}\subseteq\Langb$,
  \begin{align*}
    \Gamma\vdash_{\HC}\varphi
    \quad\Longleftrightarrow\quad
    \Gamma\models_{C_3}\varphi.
  \end{align*}
\end{theorem}

Before establishing soundness and strong completeness, we note
that $\mathrm{RE}_{\square}$ and $\mathrm{Nec}_{\square}$
are derivable in $\HC$. The system also admits the
negative introspection scheme
\begin{align}
  \vdash_{\HC}
  \neg\lo\beta\rightarrow\lo\neg\lo\beta,
  \label{E:C3five}
\end{align}
which follows from the instance $\alpha=\top$ of
axiom~\eqref{Ax:12}, together with
axiom~\eqref{Ax:2} and $\mathrm{RM}_{\square}$.

\begin{proposition}\label{P:C3sound}
  Every theorem of $\HC$ is valid under $C_3$ semantics.
\end{proposition}

\begin{proof}
  Let $\mathfrak M=(W,\CS,V)$ be an arbitrary covering
  model, and define $xRy$ if and only if
  $y\in N_{\CS}(x)$.
  By Lemma~\ref{L:red}, $R$ is a preorder.
  Since $R(x)=N_{\CS}(x)$, the definition of $C_3$ gives
  \begin{align*}
    \mathfrak M,x\models_{C_3}\lo\alpha
     & \iff
    \exists y\in R(x)\,
    \bigl(R(y)\subseteq
    \truth{\alpha}_{\mathfrak M}^{C_3}\bigr).
  \end{align*}

  The Boolean clauses ensure soundness of the
  propositional axioms and MP.
  Reflexivity ensures that $x\in R(x)$ and that
  every $R(y)$ is nonempty.
  Consequently, $\lo\top$ is true at every point
  and $\lo\bot$ is false at every point, validating
  \eqref{Ax:2} and~\eqref{Ax:10}.

  For $\mathrm{RM}_{\square}$, suppose
  $\alpha\rightarrow\beta$ is valid.
  Then
  $\truth{\alpha}_{\mathfrak M}^{C_3}
    \subseteq\truth{\beta}_{\mathfrak M}^{C_3}$.
  If $\mathfrak M,x\models_{C_3}\lo\alpha$,
  choose $y\in R(x)$ such that
  \begin{align*}
    R(y)\subseteq\truth{\alpha}_{\mathfrak M}^{C_3}
    \subseteq\truth{\beta}_{\mathfrak M}^{C_3}.
  \end{align*}
  The satisfaction clause gives
  $\mathfrak M,x\models_{C_3}\lo\beta$.
  Thus $\mathrm{RM}_{\square}$ preserves validity.

  For~\eqref{Ax:11}, suppose
  $\mathfrak M,x\models_{C_3}\lo\alpha$.
  Choose $y\in R(x)$ with
  $R(y)\subseteq\truth{\alpha}_{\mathfrak M}^{C_3}$.
  For every $z\in R(y)$, transitivity gives
  \begin{align*}
    R(z)\subseteq R(y)
    \subseteq\truth{\alpha}_{\mathfrak M}^{C_3}.
  \end{align*}
  Since $z\in R(z)$, the satisfaction clause yields
  $\mathfrak M,z\models_{C_3}\lo\alpha$.
  Hence
  \begin{align*}
    R(y)\subseteq
    \truth{\alpha\land\lo\alpha}_{\mathfrak M}^{C_3}.
  \end{align*}
  As $y\in R(x)$, we obtain
  $\mathfrak M,x\models_{C_3}
    \lo(\alpha\land\lo\alpha)$.

  For~\eqref{Ax:12}, suppose
  $\mathfrak M,x\models_{C_3}
    \lo\alpha\land\neg\lo\beta$.
  There is then a point $y\in R(x)$ such that
  $R(y)\subseteq\truth{\alpha}_{\mathfrak M}^{C_3}$.
  No point $z\in R(y)$ can satisfy $\lo\beta$.
  Otherwise, there would be $w\in R(z)$ such that
  $R(w)\subseteq\truth{\beta}_{\mathfrak M}^{C_3}$.
  Transitivity would give $w\in R(x)$, and hence
  $\mathfrak M,x\models_{C_3}\lo\beta$,
  contrary to the assumption.
  Therefore
  \begin{align*}
    R(y)\subseteq
    \truth{\alpha\land\neg\lo\beta}_{\mathfrak M}^{C_3}.
  \end{align*}
  Using $y\in R(x)$ again, we obtain
  $\mathfrak M,x\models_{C_3}
    \lo(\alpha\land\neg\lo\beta)$.

  We verify~\eqref{Ax:13} and~\eqref{Ax:14} together.
  Put
  \begin{align*}
    \kappa
     & :=\lo(\varphi\rightarrow\psi)
    \rightarrow(\lo\varphi\rightarrow\lo\psi), \\
    \theta
     & :=\lo\varphi\rightarrow\varphi.
  \end{align*}
  Suppose $\mathfrak M,x\models_{C_3}\lo\gamma$.
  We must show that both $\lo(\gamma\land\kappa)$
  and $\lo(\gamma\land\theta)$ hold at $x$.
  Choose $u\in R(x)$ such that
  \begin{align*}
    R(u)\subseteq\truth{\gamma}_{\mathfrak M}^{C_3}.
  \end{align*}

  If no point of $R(u)$ satisfies $\lo\varphi$,
  then both $\kappa$ and $\theta$ hold throughout
  $R(u)$. Since $\gamma$ also holds at every point
  of $R(u)$ and $u\in R(x)$, the satisfaction
  clause yields both required conclusions.

  Otherwise, choose $z\in R(u)$ satisfying
  $\lo\varphi$, and then choose $v\in R(z)$ with
  $R(v)\subseteq\truth{\varphi}_{\mathfrak M}^{C_3}$.
  Transitivity gives
  \begin{align*}
    v\in R(x),
    \qquad
    R(v)\subseteq R(u)
    \subseteq\truth{\gamma}_{\mathfrak M}^{C_3}.
  \end{align*}
  Every point of $R(v)$ satisfies $\varphi$,
  so $\theta$ holds throughout $R(v)$.

  To show that $\kappa$ also holds throughout $R(v)$,
  fix $w\in R(v)$ and assume
  \begin{align*}
    \mathfrak M,w\models_{C_3}
    \lo(\varphi\rightarrow\psi)\land\lo\varphi.
  \end{align*}
  The first conjunct provides $t\in R(w)$ such that
  \begin{align*}
    R(t)\subseteq
    \truth{\varphi\rightarrow\psi}_{\mathfrak M}^{C_3}.
  \end{align*}
  Since $w\in R(v)$ and $t\in R(w)$, transitivity
  gives $R(t)\subseteq R(v)$.
  By the choice of $v$,
  \begin{align*}
    R(t)\subseteq R(v)
    \subseteq\truth{\varphi}_{\mathfrak M}^{C_3}.
  \end{align*}
  Thus every point of $R(t)$ satisfies both
  $\varphi$ and $\varphi\rightarrow\psi$,
  and hence satisfies $\psi$.
  Therefore
  \begin{align*}
    R(t)\subseteq\truth{\psi}_{\mathfrak M}^{C_3}.
  \end{align*}
  Together with $t\in R(w)$, this gives
  $\mathfrak M,w\models_{C_3}\lo\psi$.
  We have therefore shown that whenever the two
  antecedents in $\kappa$ hold at $w$, its consequent
  holds there as well.
  Since $w\in R(v)$ was arbitrary, $\kappa$ holds
  throughout $R(v)$.

  Consequently, both $\gamma\land\kappa$ and
  $\gamma\land\theta$ hold throughout $R(v)$.
  As $v\in R(x)$, the satisfaction clause yields
  \begin{align*}
    \mathfrak M,x & \models_{C_3}\lo(\gamma\land\kappa), \\
    \mathfrak M,x & \models_{C_3}\lo(\gamma\land\theta).
  \end{align*}
 These are precisely the consequents of axiom
 schemes~\eqref{Ax:13} and~\eqref{Ax:14}, respectively.
\end{proof}

\subsection{Strong Completeness}\label{S:C3comp}

To establish strong completeness, we show that every
$\HC$-consistent set of formulas is satisfiable under
$C_3$ semantics. By the Lindenbaum lemma, it suffices
to show that every $\HC$-maximal consistent set is
satisfiable under $C_3$ semantics.

The proof proceeds by constructing a covering model
from auxiliary $\mathrm{S5}$ models. To establish
the consistency of certain sets of formulas needed
for this construction, we first prove the following
derivation property relating $\mathrm{S5}$ and $\HC$.

\begin{lemma}[Insertion of $\mathrm{S5}$ Theorems]
  \label{L:C3lift}
  If $\vdash_{\mathrm{S5}}\theta$, then, for every
  $\gamma\in\Langb$,
  \begin{align}
    \vdash_{\HC}
    \lo\gamma\rightarrow\lo(\gamma\land\theta).
    \label{E:C3lift}
  \end{align}
\end{lemma}

\begin{proof}
  We prove~\eqref{E:C3lift} for every $\gamma\in\Langb$
  by induction on an $\mathrm{S5}$ derivation of $\theta$.

  If $\theta$ is a propositional axiom or an instance
  of~\eqref{Ax:7}, then $\vdash_{\HC}\theta$,
  using~\eqref{E:C3five} in the latter case.
  Propositional reasoning gives
  $\vdash_{\HC}\gamma\rightarrow(\gamma\land\theta)$,
  and $\mathrm{RM}_{\square}$ yields~\eqref{E:C3lift}.
  If $\theta$ is an instance of~\eqref{Ax:3}
  or~\eqref{Ax:4}, the required implication is
  an instance of~\eqref{Ax:13} or~\eqref{Ax:14},
  respectively.

  Suppose $\theta$ is obtained by MP from $\rho$
  and $\rho\rightarrow\theta$.
  Fix $\gamma\in\Langb$.
  Applying the induction hypothesis to $\rho$
  with $\gamma$, and to $\rho\rightarrow\theta$
  with $\gamma\land\rho$, gives
  \begin{align*}
     & \vdash_{\HC}
    \lo\gamma\rightarrow\lo(\gamma\land\rho), \\
     & \vdash_{\HC}
    \lo(\gamma\land\rho)\rightarrow
    \lo\bigl(\gamma\land\rho
    \land(\rho\rightarrow\theta)\bigr).
  \end{align*}
  Applying $\mathrm{RM}_{\square}$ to the
  propositional tautology
  \begin{align*}
     & (\gamma\land\rho\land(\rho\rightarrow\theta))
    \rightarrow(\gamma\land\theta)
  \end{align*}
  and composing the resulting implication with
  the preceding two yields
  \begin{align*}
     & \vdash_{\HC}
    \lo\gamma\rightarrow\lo(\gamma\land\theta).
  \end{align*}

  Finally, suppose $\theta=\lo\rho$ is obtained
  by necessitation from $\rho$.
  Fix $\gamma\in\Langb$ and put
  $\eta:=\gamma\land\rho$.
  The induction hypothesis and~\eqref{Ax:11} give
  \begin{align*}
     & \vdash_{\HC}\lo\gamma\rightarrow\lo\eta, \\
     & \vdash_{\HC}
    \lo\eta\rightarrow\lo(\eta\land\lo\eta).
  \end{align*}
  Since $\eta\rightarrow\rho$ is a tautology,
  $\mathrm{RM}_{\square}$ gives
  $\vdash_{\HC}\lo\eta\rightarrow\lo\rho$.
  Together with the tautology
  $\eta\rightarrow\gamma$, this yields
  \begin{align*}
     & \vdash_{\HC}
    (\eta\land\lo\eta)
    \rightarrow(\gamma\land\lo\rho).
  \end{align*}
  Another application of $\mathrm{RM}_{\square}$
  gives
  \begin{align*}
     & \vdash_{\HC}
    \lo(\eta\land\lo\eta)
    \rightarrow\lo(\gamma\land\lo\rho).
  \end{align*}
  Composing these implications, we obtain
  \begin{align*}
     & \vdash_{\HC}
    \lo\gamma\rightarrow\lo(\gamma\land\lo\rho),
  \end{align*}
  which is~\eqref{E:C3lift} for $\theta=\lo\rho$.
\end{proof}

We now apply this property to the formulas that each
auxiliary model must satisfy. The relevant set contains
one selected boxed formula from $\Delta$ and all
negated boxed formulas from $\Delta$.

\begin{lemma}[An $\mathrm{S5}$-Consistency Result]
  \label{L:clustercons}
  Let $\Delta$ be an $\HC$-maximal consistent set.
  For every $\lo\alpha\in\Delta$, the set
  \begin{align}
    \Sigma_\alpha
    :=\{\lo\alpha\}\cup
    \{\neg\lo\beta:\neg\lo\beta\in\Delta\}
    \label{E:Sigmaalpha}
  \end{align}
  is $\mathrm{S5}$-consistent.
\end{lemma}

\begin{proof}
  Suppose $\Sigma_\alpha$ is $\mathrm{S5}$-inconsistent.
  Then for some $n\geq0$ there are formulas
  $\neg\lo\beta_1,\ldots,\neg\lo\beta_n$ in $\Delta$ such that
  \begin{align*}
    \vdash_{\mathrm{S5}}\neg\delta,
    \qquad
    \delta:=\lo\alpha\land
    \bigwedge_{i=1}^{n}\neg\lo\beta_i.
  \end{align*}
  Put $\rho:=\alpha\land\delta$ and define
  $\eta_0:=\alpha\land\lo\alpha$ and
  $\eta_k:=\eta_{k-1}\land\neg\lo\beta_k$
  for $1\leq k\leq n$.
  Axiom~\eqref{Ax:11} gives
  $\vdash_{\HC}\delta\rightarrow\lo\eta_0$.
  For each $k$, axiom~\eqref{Ax:12} gives
  \begin{align*}
     & \vdash_{\HC}
    (\lo\eta_{k-1}\land\neg\lo\beta_k)
    \rightarrow\lo\eta_k.
  \end{align*}
  Since each $\neg\lo\beta_k$ is a conjunct of $\delta$,
  induction yields
  $\vdash_{\HC}\delta\rightarrow\lo\eta_n$.
  As $\eta_n$ is propositionally equivalent to $\rho$,
  replacement gives
  \begin{align*}
     & \vdash_{\HC}\delta\rightarrow\lo\rho.
  \end{align*}
  By Lemma~\ref{L:C3lift}, applied to the
  $\mathrm{S5}$ theorem $\neg\delta$,
  \begin{align*}
    \vdash_{\HC}
    \lo\rho\rightarrow\lo(\rho\land\neg\delta).
  \end{align*}
  Since $\rho\rightarrow\delta$ is a tautology,
  $\mathrm{RM}_{\square}$ yields
  \begin{align*}
    \vdash_{\HC}
    \lo(\rho\land\neg\delta)\rightarrow\lo\bot.
  \end{align*}
  Combining these implications with~\eqref{Ax:10}
  gives $\vdash_{\HC}\neg\delta$.
  However, every conjunct of $\delta$ belongs
  to $\Delta$, contradicting its consistency.
\end{proof}

We now use Lemma~\ref{L:clustercons} and the strong
completeness of $\mathrm{S5}$ to obtain the witness
models required for the covering construction.

\begin{lemma}[Existence of Witness Models]
  \label{L:C3witnessmodels}
  Let $\Delta$ be an $\HC$-maximal consistent set
  and suppose $\lo\alpha\in\Delta$.
  There exists a Kripke model
  \begin{align*}
    \mathfrak M_\alpha
    =(W_\alpha,W_\alpha\times W_\alpha,V_\alpha),
  \end{align*}
  with $W_\alpha\ne\varnothing$, satisfying:
  \begin{enumerate}
    \item Every point of $W_\alpha$ satisfies $\alpha$.
    \item For every $\neg\lo\beta\in\Delta$,
          some point of $W_\alpha$ falsifies $\beta$.
  \end{enumerate}
\end{lemma}

\begin{proof}
  Let $\Sigma_\alpha$ be as in~\eqref{E:Sigmaalpha}.
  By Lemma~\ref{L:clustercons} and the strong completeness
  of $\mathrm{S5}$, there are a Kripke model
  $\mathfrak N=(U,E,V_0)$, with $E$ an equivalence
  relation, and $w\in U$ such that
  $\mathfrak N,w\models_{\mathrm K}\Sigma_\alpha$.

  Put $W_\alpha:=E(w)$ and define
  \begin{align*}
    \mathfrak M_\alpha
                & :=(W_\alpha,W_\alpha\times W_\alpha,V_\alpha), \\
    V_\alpha(p) & :=V_0(p)\cap W_\alpha.
  \end{align*}
  Since $E$ is an equivalence relation, $w\in W_\alpha$
  and $E(u)=W_\alpha$ for every $u\in W_\alpha$.
  Thus, $\mathfrak M_\alpha$ is the restriction of
  $\mathfrak N$ to the equivalence class $W_\alpha$.
  By a straightforward induction on $\chi$, we obtain
  that, for every $u\in W_\alpha$ and $\chi\in\Langb$,
  \begin{align*}
  	\mathfrak M_\alpha,u\models_{\mathrm K}\chi
  	\quad\Longleftrightarrow\quad
  	\mathfrak N,u\models_{\mathrm K}\chi.
  \end{align*}
  In particular, since $w\in W_\alpha$ and
  $\mathfrak N,w\models_{\mathrm K}\Sigma_\alpha$,
  we have
  $\mathfrak M_\alpha,w\models_{\mathrm K}\Sigma_\alpha$.

  Since $\lo\alpha\in\Sigma_\alpha$,
  $\mathfrak M_\alpha,u\models_{\mathrm K}\alpha$
  for every $u\in W_\alpha$.
  For each $\neg\lo\beta\in\Delta$, we have
  $\neg\lo\beta\in\Sigma_\alpha$, so
  $\mathfrak M_\alpha,u\not\models_{\mathrm K}\beta$
  for some $u\in W_\alpha$.
\end{proof}

We now construct the covering model.
Fix an $\HC$-maximal consistent set $\Delta$ and put
\begin{align*}
  J:=\{\alpha\in\Langb:\lo\alpha\in\Delta\}.
\end{align*}
Since $\lo\top\in\Delta$, the set $J$ is nonempty.
For each $\alpha\in J$, choose a model as in
Lemma~\ref{L:C3witnessmodels}:
\[
  \mathfrak M_\alpha
  :=(W_\alpha,W_\alpha\times W_\alpha,V_\alpha).
\]
Take pairwise disjoint copies of their universes,
choose a fresh point $r$, and define
\begin{align*}
  W   & :=\{r\}\cup\bigcup_{\alpha\in J}W_\alpha,\notag \\
  \CS & :=\{W\}\cup\{W_\alpha:\alpha\in J\}.
\end{align*}
All members of $\CS$ are nonempty, and $W\in\CS$,
so $(W,\CS)$ is a covering space.
Define $V$ to agree with $V_\alpha$ on each $W_\alpha$
and, for every propositional variable $p$, put
\begin{align*}
  r\in V(p)\quad\Longleftrightarrow\quad p\in\Delta.
\end{align*}
Let $\mathfrak M:=(W,\CS,V)$.

Only the block $W$ contains $r$, whereas a point of
$W_\alpha$ belongs precisely to $W_\alpha$ and $W$.
Consequently,
\begin{align}
  N_{\CS}(r)=W,
  \qquad
  N_{\CS}(u)=W_\alpha
  \quad(u\in W_\alpha).
  \label{E:C3neighborhoods}
\end{align}
The following lemma connects $\mathrm{S5}$ satisfaction
in the auxiliary models with $C_3$ satisfaction in
the covering model.

\begin{lemma}[Truth Preservation Within Blocks]
  \label{L:C3blocktruth}
  For every $\alpha\in J$, $u\in W_\alpha$, and
  $\chi\in\Langb$,
  \begin{align}
    \mathfrak M,u\models_{C_3}\chi
    \quad\Longleftrightarrow\quad
    \mathfrak M_\alpha,u\models_{\mathrm K}\chi.
    \label{E:C3clusttruth}
  \end{align}
\end{lemma}

\begin{proof}
  We proceed by induction on $\chi$.
  The atomic case follows from the definition of $V$,
  and the Boolean cases follow from the induction
  hypothesis.

  For the modal case, let $u\in W_\alpha$.
  Since $N_{\CS}(u)=W_\alpha$,
  $N_{\CS}(y)=W_\alpha$ for every $y\in W_\alpha$,
  and $W_\alpha\ne\varnothing$, we obtain
  \begin{align*}
    \mathfrak M,u\models_{C_3}\lo\psi
     & \iff
    \exists y\in N_{\CS}(u)\,
    \bigl(N_{\CS}(y)\subseteq
    \truth{\psi}_{\mathfrak M}^{C_3}\bigr)            \\
     & \iff
    W_\alpha\subseteq\truth{\psi}_{\mathfrak M}^{C_3} \\
     & \iff
    \mathfrak M,v\models_{C_3}\psi
    \text{ for every }v\in W_\alpha                   \\
     & \iff
    \mathfrak M_\alpha,v\models_{\mathrm K}\psi
    \text{ for every }v\in W_\alpha                   \\
     & \iff
    \mathfrak M_\alpha,u\models_{\mathrm K}\lo\psi.
  \end{align*}
  The penultimate equivalence uses the induction hypothesis,
  and the last uses the accessibility relation
  $W_\alpha\times W_\alpha$ of $\mathfrak M_\alpha$.
\end{proof}

Using the preceding lemma together with
Lemma~\ref{L:C3witnessmodels}, we now show that
the distinguished point $r$ satisfies precisely
the formulas in $\Delta$ under $C_3$ semantics.

\begin{lemma}[Truth at the Distinguished Point]
  \label{L:C3roottruth}
  Let $\mathfrak M=(W,\CS,V)$ be the covering model
  constructed above from $\Delta$, with distinguished
  point $r$.
  Then, for every $\chi\in\Langb$,
  \begin{align}
    \mathfrak M,r\models_{C_3}\chi
    \quad\Longleftrightarrow\quad
    \chi\in\Delta.
    \label{E:C3roottruth}
  \end{align}
\end{lemma}

\begin{proof}
  We first record the modal satisfaction clause at $r$.
  By~\eqref{E:C3neighborhoods},
  \begin{align}
    \mathfrak M,r\models_{C_3}\lo\psi
     & \iff
    \exists y\in W\,
    \bigl(N_{\CS}(y)\subseteq
    \truth{\psi}_{\mathfrak M}^{C_3}\bigr)\notag \\
     & \iff
    \exists\alpha\in J\,
    \bigl(W_\alpha\subseteq
    \truth{\psi}_{\mathfrak M}^{C_3}\bigr).
    \label{E:C3rootbox}
  \end{align}
  For the second equivalence, if $y\in W_\alpha$,
  then $N_{\CS}(y)=W_\alpha$.
  If $y=r$, then $N_{\CS}(y)=W$, so the required
  inclusion holds for every $W_\alpha$; recall that
  $J\ne\varnothing$.
  Conversely, if
  $W_\alpha\subseteq\truth{\psi}_{\mathfrak M}^{C_3}$,
  choose any $y\in W_\alpha$.
  Then $N_{\CS}(y)=W_\alpha$, giving the required
  inclusion.

  We prove~\eqref{E:C3roottruth} by induction on $\chi$.
  The atomic case follows from the definition of $V$,
  and the Boolean cases follow from the induction
  hypothesis and maximal consistency of $\Delta$.

  For the modal case, suppose first that
  $\lo\psi\in\Delta$.
  Then $\psi\in J$, and
  Lemma~\ref{L:C3witnessmodels} gives
  $\mathfrak M_\psi,u\models_{\mathrm K}\psi$
  for every $u\in W_\psi$.
  By Lemma~\ref{L:C3blocktruth},
  $\mathfrak M,u\models_{C_3}\psi$ for every
  $u\in W_\psi$.
  Thus
  \begin{align*}
    W_\psi\subseteq
    \truth{\psi}_{\mathfrak M}^{C_3},
  \end{align*}
  and~\eqref{E:C3rootbox} yields
  $\mathfrak M,r\models_{C_3}\lo\psi$.

  Conversely, suppose $\lo\psi\notin\Delta$.
  Maximal consistency gives $\neg\lo\psi\in\Delta$.
  For each $\alpha\in J$,
  Lemma~\ref{L:C3witnessmodels} provides
  $u\in W_\alpha$ such that
  $\mathfrak M_\alpha,u\not\models_{\mathrm K}\psi$.
  By Lemma~\ref{L:C3blocktruth},
  $\mathfrak M,u\not\models_{C_3}\psi$.
  Hence
  \begin{align*}
    W_\alpha\not\subseteq
    \truth{\psi}_{\mathfrak M}^{C_3}
    \qquad\text{for every }\alpha\in J.
  \end{align*}
  Equation~\eqref{E:C3rootbox} therefore gives
  $\mathfrak M,r\not\models_{C_3}\lo\psi$,
  completing the induction.
\end{proof}

\begin{proof}[Proof of Theorem~\ref{T:C3}]
  Soundness follows from Proposition~\ref{P:C3sound}.
  For strong completeness, suppose
  $\Gamma\nvdash_{\HC}\varphi$.
  Then $\Gamma\cup\{\neg\varphi\}$ is $\HC$-consistent
  and extends to an $\HC$-maximal consistent set $\Delta$.
  The preceding construction and
  Lemma~\ref{L:C3roottruth} provide a covering model
  $\mathfrak M$ and a point $r$ such that
  $\mathfrak M,r\models_{C_3}\Delta$.
  Since $\Gamma\cup\{\neg\varphi\}\subseteq\Delta$,
  we obtain $\Gamma\not\models_{C_3}\varphi$.
\end{proof}

\subsection{An Equivalent Axiomatization Using
  \texorpdfstring{$\mathrm{S5}$}{S5}}\label{S:C3SC}

Lemma~\ref{L:clustercons} also enables us to obtain
an alternative axiomatization of $\operatorname{Log}(C_3)$
based on derivability in $\mathrm{S5}$.

\begin{definition}\label{D:HC3prime}
  The deductive system $\HCprime$ has as axioms
  all instances of classical propositional tautologies,
  axiom~\eqref{Ax:2}, and every formula of the form
  \begin{align}
    \lo\alpha\rightarrow
    \bigvee_{i=1}^{n}\lo\beta_i
    \label{E:SCaxiom}
  \end{align}
  that is a theorem of $\mathrm{S5}$, where $n\geq0$,
  $\alpha,\beta_1,\ldots,\beta_n\in\Langb$, and the
  empty disjunction is understood as $\bot$.
  The sole inference rule is modus ponens.
\end{definition}

\begin{theorem}[Equivalent Axiomatization]
  \label{T:C3equiv}
  For every $\varphi\in\Langb$,
  \begin{align}
    \vdash_{\HCprime}\varphi
    \quad\Longleftrightarrow\quad
    \vdash_{\HC}\varphi.
    \label{E:C3equiv}
  \end{align}
  Consequently, $\HCprime$ is sound and strongly
  complete for $C_3$-semantics.
\end{theorem}

\begin{proof}
	Since every axiom of $\HCprime$ is a theorem of
	$\mathrm{S5}$ and modus ponens preserves derivability
	in $\mathrm{S5}$, we have
	\begin{align*}
		\vdash_{\HCprime}\varphi
		\quad\Longrightarrow\quad
		\vdash_{\mathrm{S5}}\varphi.
	\end{align*}
	
	We first show that every theorem of $\HC$ is
	derivable in $\HCprime$.
	The propositional axioms and axiom~\eqref{Ax:2}
	are common to both systems.
	Axiom~\eqref{Ax:10} is propositionally equivalent
	to the $\mathrm{S5}$ theorem
	$\lo\bot\rightarrow\bot$, which is an axiom of
	$\HCprime$ of the form~\eqref{E:SCaxiom} with $n=0$.
	Hence axiom~\eqref{Ax:10} is derivable in $\HCprime$.
	
	By axiom~\eqref{Ax:5} and preservation of
	conjunction in $\mathrm{S5}$, we have
	\begin{align*}
		&\vdash_{\mathrm{S5}}
		\lo\alpha\rightarrow\lo\lo\alpha,\\
		&\vdash_{\mathrm{S5}}
		(\lo\alpha\land\lo\lo\alpha)
		\rightarrow\lo(\alpha\land\lo\alpha).
	\end{align*}
	It follows by propositional reasoning that
	\begin{align*}
		\vdash_{\mathrm{S5}}
		\lo\alpha\rightarrow\lo(\alpha\land\lo\alpha).
	\end{align*}
	Thus, every instance of scheme~\eqref{Ax:11}
	is an axiom of $\HCprime$ of the
	form~\eqref{E:SCaxiom} with $n=1$.
	
	Further, for every $\mathrm{S5}$ theorem $\theta$,
	necessitation and preservation of conjunction give
	\begin{align*}
		\vdash_{\mathrm{S5}}
		\lo\gamma\rightarrow\lo(\gamma\land\theta).
	\end{align*}
	Taking $\theta$ to be an instance of
	axiom~\eqref{Ax:3} or~\eqref{Ax:4}, respectively,
	shows that every instance of
	schemes~\eqref{Ax:13} and~\eqref{Ax:14}
	is an $\mathrm{S5}$ theorem of the
	form~\eqref{E:SCaxiom} with $n=1$,
	and hence an axiom of $\HCprime$.
	
	By axiom~\eqref{Ax:7} and preservation of
	conjunction in $\mathrm{S5}$, we have
	\begin{align*}
		&\vdash_{\mathrm{S5}}
		\neg\lo\beta\rightarrow\lo\neg\lo\beta,\\
		&\vdash_{\mathrm{S5}}
		(\lo\alpha\land\lo\neg\lo\beta)
		\rightarrow\lo(\alpha\land\neg\lo\beta).
	\end{align*}
	By propositional reasoning, it follows that
	\begin{align*}
		\vdash_{\mathrm{S5}}
		\lo\alpha\rightarrow
		\bigl(\lo\beta\lor
		\lo(\alpha\land\neg\lo\beta)\bigr).
	\end{align*}
	The latter formula is an axiom of $\HCprime$
	of the form~\eqref{E:SCaxiom} with $n=2$
	and is propositionally equivalent to
	axiom~\eqref{Ax:12}.
	Hence axiom~\eqref{Ax:12} is derivable in $\HCprime$.
	
	It remains to show that the rule
	$\mathrm{RM}_{\square}$ is admissible in $\HCprime$.
	Suppose $\vdash_{\HCprime}\varphi\rightarrow\psi$.
	Then $\vdash_{\mathrm{S5}}\varphi\rightarrow\psi$,
	and by monotonicity of the box modality
	in $\mathrm{S5}$, we have
	$\vdash_{\mathrm{S5}}\lo\varphi\rightarrow\lo\psi$.
	Since $\lo\varphi\rightarrow\lo\psi$ is an
	axiom of $\HCprime$ of the form~\eqref{E:SCaxiom}
	with $n=1$, we have
	$\vdash_{\HCprime}\lo\varphi\rightarrow\lo\psi$.
	This establishes the first inclusion.
	
	Conversely, suppose that an axiom
	of $\HCprime$ of the form~\eqref{E:SCaxiom}
	is not derivable in $\HC$.
	Then there exists an $\HC$-maximal consistent
	set $\Delta$ containing $\lo\alpha$ and
	$\neg\lo\beta_i$ for every $1\leq i\leq n$.
	By Lemma~\ref{L:clustercons}, the corresponding
	set $\Sigma_\alpha$ is $\mathrm{S5}$-consistent.
	However, since $\Sigma_\alpha$ contains $\lo\alpha$
	and all the formulas $\neg\lo\beta_i$,
	it is inconsistent with the $\mathrm{S5}$ theorem
	\begin{align*}
		\lo\alpha\rightarrow
		\bigvee_{i=1}^{n}\lo\beta_i.
	\end{align*}
	This contradiction shows that every axiom of
	$\HCprime$ of the form~\eqref{E:SCaxiom}
	is derivable in $\HC$.
	Since the remaining axioms of $\HCprime$ are
	also axioms of $\HC$ and modus ponens is a rule
	of both systems, the reverse inclusion follows.
	
	Soundness and strong completeness of $\HCprime$
	now follow from~\eqref{E:locderiv} and
	Theorem~\ref{T:C3}.
\end{proof}

\subsection{Comparison with
  \texorpdfstring{$P_2$ and $P_3$}{P2 and P3}}\label{S:C3comparison}

On every covering space, the lower approximation
operators satisfy
\begin{align}
  \underline{P_2}(X)
  \subseteq\underline{P_3}(X)
  =I_{\CS}(X)
  \subseteq\underline{C_3}(X)
  \qquad(X\subseteq W).
  \label{E:P3incl}
\end{align}
For the first inclusion, if $x\in F_{\CS}(y)\subseteq X$,
some block $C\in\CS$ contains both $x$ and $y$.
Then $x\in C\subseteq F_{\CS}(y)\subseteq X$, so
$x\in I_{\CS}(X)$.
For the second, if $x\in C\subseteq X$ for some
$C\in\CS$, then $N_{\CS}(x)\subseteq X$.
Together with $x\in N_{\CS}(x)$, this gives
$x\in\underline{C_3}(X)$.

Both inclusions can be strict: for $W=\{a,b\}$ and
$\CS=\{\{a\},W\}$, the lower approximations of $\{a\}$
under $P_2$, $P_3$, and $C_3$ are respectively
$\varnothing$, $\{a\}$, and $W$.
Boolean duality gives the reverse inclusions for
the upper operators.
This ordering of operators coexists with the following
incomparability of their modal logics.

\begin{proposition}[Incomparability and Nonnormality]
  \label{P:incomp}
  The logic of $C_3$ and the common logic of $P_2$
  and $P_3$ are incomparable and nonnormal.
\end{proposition}

\begin{proof}
  By Theorem~\ref{T:P2}, it suffices to compare
  $C_3$ and $P_2$.

  For $C_3$, consider the model
  $\mathfrak M=(W,\CS,V)$ with
  \begin{align*}
     & W=\{r,a,b\},\qquad
    \CS=\{W,\{a\},\{b\}\},                 \\
     & V(p)=\{a\},\qquad V(q)=\varnothing.
  \end{align*}
  Here $N_{\CS}(r)=W$,
  $N_{\CS}(a)=\{a\}$, and $N_{\CS}(b)=\{b\}$.
  Consequently,
  \begin{align*}
     & \mathfrak M,r\models_{C_3}
    \lo p\land\neg p\land
    \lo(p\rightarrow q)\land\neg\lo q.
  \end{align*}
  Thus~\eqref{Ax:4}, which is valid for $P_2$,
  fails for $C_3$.
  The same model also refutes~\eqref{Ax:3} at $r$.

  For $P_2$, consider $\mathfrak N=(U,\mathcal D,V')$
  with
  \begin{align*}
     & U=\{a,b,c\},\qquad
    \mathcal D=\{\{a,b\},\{b,c\}\},      \\
     & V'(p)=\{a,b\},\qquad V'(q)=\{b\}.
  \end{align*}
  The friend sets are
  $F_{\mathcal D}(a)=\{a,b\}$,
  $F_{\mathcal D}(b)=U$, and
  $F_{\mathcal D}(c)=\{b,c\}$.
  Hence
  \begin{align*}
     & \mathfrak N,c\models_{P_2}
    \neg\lo p\land\neg\lo\neg\lo p, \\
     & \mathfrak N,b\models_{P_2}
    \lo(p\rightarrow q)\land\lo p\land\neg\lo q.
  \end{align*}
  The first assertion refutes~\eqref{E:C3five},
  which is valid for $C_3$, and the second
  refutes~\eqref{Ax:3}.
  Therefore the two logics are incomparable,
  and neither is normal.
\end{proof}

Thus the pointwise inclusions in~\eqref{E:P3incl}
do not yield corresponding inclusions between modal
logics: $P_2$ and $P_3$ have the same logic despite
their different approximation operators, whereas
the logic of $C_3$ is incomparable with this common
logic.

\subsection{Relational Translation and Decidability}
\label{S:C3S4}

The relational representation of $\underline{C_3}$
established in Lemma~\ref{L:red} enables us to obtain
an alternative deductive characterization of
$\operatorname{Log}(C_3)$ in terms of $\mathrm{S4}$,
using the translation $\tau$ defined
in~\eqref{E:dualtranslation}.

\begin{proposition}\label{P:C3S4}
  For every $\Gamma\cup\{\varphi\}\subseteq\Langb$,
  \begin{align*}
    \Gamma\vdash_{\HC}\varphi
    \quad\Longleftrightarrow\quad
    \Gamma\models_{C_3}\varphi
    \quad\Longleftrightarrow\quad
    \tau[\Gamma]\vdash_{\mathrm{S4}}\tau(\varphi).
  \end{align*}
\end{proposition}

\begin{proof}
  The first equivalence follows from Theorem~\ref{T:C3}.
  For the second, the preorder representation in
  Lemma~\ref{L:red} and the truth-preservation argument
  of Proposition~\ref{P:P2KTB} give
  \begin{align*}
    \Gamma\models_{C_3}\varphi
    \quad\Longleftrightarrow\quad
    \tau[\Gamma]\semcon{\mathrm K}{\mathrm{S4}}
    \tau(\varphi).
  \end{align*}
  The required equivalence now follows from the
  soundness and strong completeness of $\mathrm{S4}$.
\end{proof}

\begin{corollary}\label{Cor:C3FMP}
  $\operatorname{Log}(C_3)$ has the finite-model
  property and is decidable.
\end{corollary}

\begin{proof}
  By the truth-preserving representation on the same
  universe in Lemma~\ref{L:red}, the finite-model property
  of $\mathrm{S4}$ carries over to $\operatorname{Log}(C_3)$.
  Decidability follows from Proposition~\ref{P:C3S4},
  since $\tau$ is computable and $\mathrm{S4}$
  is decidable.
\end{proof}

\section{Modal Logic for the Nondual System
  \texorpdfstring{$C_+$}{C+}}
\label{S:plus}

We now turn to the nondual covering systems.
Since $C_+$, $C_-$ and $C_@$ share the lower
approximation operator $I_{\CS}$, we first record
a result common to all three systems.

\begin{proposition}[Lower-Modal Fragments]
  \label{P:lowerfragments}
  For each $i\in\{+,-,@\}$ and every
  $\Gamma\cup\{\varphi\}\subseteq\Langb$,
  \begin{align*}
    \Gamma\models_{C_i}\varphi
    \quad\Longleftrightarrow\quad
    \Gamma\vdash_{\Hc^\square}\varphi.
  \end{align*}
\end{proposition}

\begin{proof}
  The lower approximation operators of $C_1$ and
  $C_i$ coincide. Hence induction on formulas in
  $\Langb$ shows that their truth sets coincide
  under the two semantics in every covering model.
  The result follows from Lemma~\ref{L:corecomp}.
\end{proof}

We begin with $C_+$, whose upper approximation
operator admits a relational representation in terms
of a preorder. Using this representation and the
bounded-morphism results of Section~\ref{S:bm},
we obtain a sound and strongly complete deductive
system in $\Lang$ with a finite basis.

\subsection{Relational Representation and Axiom Schemes}
\label{S:plusaxioms}

Recall that the lower approximation operator of $C_+$
is $I_{\CS}$, while its upper approximation operator
is given by~\eqref{E:Cplus}. The following lemma gives
an alternative expression for the latter and establishes
its relationship with $I_{\CS}$.

\begin{lemma}\label{L:Cplusrel}
  For every covering space $(W,\CS)$ and every
  $X\subseteq W$,
  \begin{align}
    \overline{C_+}(X)
     & =\bigcup_{x\in X}N_{\CS}(x),
    \label{E:Cplusid}               \\
    \overline{C_+}(I_{\CS}(X))
     & =I_{\CS}(X).
    \label{E:Cplusfix}
  \end{align}
\end{lemma}

\begin{proof}
  Let $x\in I_{\CS}(X)$. Then there exists
  $C\in\CS$ such that $x\in C\subseteq X$.
  By the definitions of $N_{\CS}(x)$ and
  $I_{\CS}(X)$, we have
  \begin{align*}
    x\in N_{\CS}(x)\subseteq C
    \subseteq I_{\CS}(X).
  \end{align*}
  Consequently,
  \begin{align}
    \bigcup_{x\in I_{\CS}(X)}N_{\CS}(x)
    =I_{\CS}(X).
    \label{E:plusinterior}
  \end{align}
  Using~\eqref{E:Cplus} and~\eqref{E:plusinterior},
  we obtain
  \begin{align*}
    \overline{C_+}(X)
     & =I_{\CS}(X)\cup
    \bigcup_{x\in B_X}N_{\CS}(x)            \\
     & =\bigcup_{x\in I_{\CS}(X)}N_{\CS}(x)
    \cup\bigcup_{x\in B_X}N_{\CS}(x)        \\
     & =\bigcup_{x\in X}N_{\CS}(x),
  \end{align*}
  where the last equality follows from
  $X=I_{\CS}(X)\cup B_X$.
  This establishes~\eqref{E:Cplusid}.
  Further, by~\eqref{E:Cplusid}
  and~\eqref{E:plusinterior},
  \begin{align*}
    \overline{C_+}(I_{\CS}(X))
    =\bigcup_{x\in I_{\CS}(X)}N_{\CS}(x)
    =I_{\CS}(X).
  \end{align*}
  Hence~\eqref{E:Cplusfix} also holds.
\end{proof}

Identity~\eqref{E:Cplusid} has also been established
in~\cite[Proposition~4.6.1(a)]{Dee17}.
We use it here to obtain a relational representation
of the upper approximation operator of $C_+$.

Recall from Lemma~\ref{L:red} that the relation
$R_N$ induced by the intersection neighborhoods
$N_{\CS}(x)$ is a preorder.
For a covering space $(W,\CS)$, we have $R_N(x)=N_{\CS}(x)$ for every $x\in W$. It
follows from~\eqref{E:Cplusid} that, for every
$X\subseteq W$,
\begin{align}
  \overline{C_+}(X)
   & =\bigcup_{x\in X}R_N(x)\notag \\
   & =\langle R_N^{-1}\rangle X.
  \label{E:Cplusdiamond}
\end{align}
Thus, under $C_+$ semantics, $\td$ and its Boolean
dual $\tu$ are interpreted as the relational
diamond and box modalities, respectively, with
respect to the preorder $R_N^{-1}$. This yields
an exact characterization of the $\Langu$-fragment.

\begin{proposition}\label{P:plusupperfragment}
  Regard $\mathrm{S4}$ as a deductive system in
  $\Langu$, with $\tu$ as its necessity modality.
  For every $\alpha\in\Langu$,
  \begin{align*}
    \models_{C_+}\alpha
    \quad\Longleftrightarrow\quad
    \vdash_{\mathrm{S4}}\alpha.
  \end{align*}
\end{proposition}

\begin{proof}
  Using~\eqref{E:Cplusdiamond}, a straightforward
  induction on formulas shows that, for every
  $\alpha\in\Langu$, the truth set of $\alpha$ in a
  covering model under $C_+$ semantics coincides with
  its truth set in the Kripke model based on the
  preorder $R_N^{-1}$ with the same valuation.
  Conversely, every preorder $R$ on a nonempty set
  $W$ is of the form $R_N^{-1}$ for some covering
  of $W$: apply Lemma~\ref{L:red} to the preorder
  $R^{-1}$. Thus validity in $\Langu$ under $C_+$
  semantics coincides with validity over
  $\mathrm{S4}$-frames. The result follows from
  the soundness and completeness of $\mathrm{S4}$.
\end{proof}

Proposition~\ref{P:plusupperfragment} motivates
the inclusion of the $\mathrm{S4}$ principles for
$\tu$ in the deductive system for $C_+$, while
identity~\eqref{E:Cplusfix} gives rise to an
interaction axiom involving $\lo$ and $\td$.

\begin{definition}\label{D:Hp}
  Let $\Hp$ be the deductive system in $\Lang$
  obtained by extending $\Hc$
  (Definition~\ref{D:core}) with the axiom schemes
  (K$_\tu$), (T$_\tu$), (4$_\tu$), the rule
  (Nec$_\tu$), and the following axiom scheme:
  \begin{align}
    \td\lo\alpha\rightarrow\lo\alpha.
    \tag{$\mathrm{I}_+$}\label{Ax:plusI}
  \end{align}
\end{definition}

\begin{lemma}[Soundness]\label{L:Hpsound}
  For every $\alpha\in\Lang$,
  \begin{align*}
    \vdash_{\Hp}\alpha
    \quad\Longrightarrow\quad
    \models_{C_+}\alpha.
  \end{align*}
\end{lemma}

\begin{proof}
  The axiom schemes of $\Hc$ are valid under
  $C_+$ semantics, since the lower approximation
  operator is $I_{\CS}$.
  The rules of $\Hc$ preserve validity.

  By~\eqref{E:Cplusdiamond}, $\tu$ is interpreted
  as the relational box modality with respect to
  a preorder. Consequently, the axiom schemes
  (K$_\tu$), (T$_\tu$), and (4$_\tu$) are valid,
  and the rule (Nec$_\tu$) preserves validity.
  The validity of axiom~\eqref{Ax:plusI} follows
  from~\eqref{E:Cplusfix}.
  Hence every theorem of $\Hp$ is valid under
  $C_+$ semantics.
\end{proof}

\subsection{Bounded Morphic Representation and Strong Completeness}
\label{S:pluscomp}

To establish strong completeness of $\Hp$, we use
auxiliary structures of the form $(W,I_{\BS},D_Q)$,
where $Q$ is a preorder on a nonempty set $W$ and
$\BS$ is a covering of $W$ consisting of $Q$-upward
closed sets. Recall that a set $S\subseteq W$ is
\emph{$Q$-upward closed} if $x\in S$ and $xQy$
imply $y\in S$. The operator $D_Q$, defined
in~\eqref{E:forwardimage}, satisfies
\begin{align}
  D_Q(X)=\bigcup_{x\in X}Q(x)
  =\langle Q^{-1}\rangle X
  \qquad(X\subseteq W).
  \label{E:plusDQ}
\end{align}

We first show that every such structure is a bounded
morphic image of a covering space equipped with the
approximation operators of $C_+$. By
Lemma~\ref{L:bmtruth}, this representation will enable
us to transfer satisfiability from the canonical model
to a covering model under $C_+$ semantics.

\begin{lemma}[Bounded Morphic Representation]
  \label{L:twocopy}
  Let $Q$ be a preorder on a nonempty set $W$
  and $\BS$ a covering of $W$ consisting of
  $Q$-upward closed sets.
  Then there exist a covering space $(U,\CS)$
  and a surjective bounded morphism
  \begin{align*}
    f:(U,I_{\CS},\overline{C_+})
    \longrightarrow (W,I_{\BS},D_Q).
  \end{align*}
  Moreover, the covering space can be chosen with
  $U=W\times\{0,1\}$; in particular, if $W$ is finite,
  then $|U|=2|W|$.
\end{lemma}
\begin{proof}
  Put $U:=W\times\{0,1\}$ and define
  $f:U\to W$ by $f(x,j):=x$.
  Clearly, $f$ is surjective.

  For every $x\in W$ and $j\in\{0,1\}$, put
  \begin{align*}
    T_{x,j}:=(Q(x)\times\{j\})
    \cup(W\times\{1-j\}).
  \end{align*}
  Define
  \begin{align}
    \CS:=\{S\times\{j\}:S\in\BS\cup\{W\},\
    j\in\{0,1\}\}
    \cup\{T_{x,j}:x\in W,\ j\in\{0,1\}\}.
    \label{E:twocopyblocks}
  \end{align}
  Clearly, $\CS$ is a covering of $U$.
  We show that, for every $X\subseteq W$,
  \begin{align}
    I_{\CS}(f^{-1}[X])
     & =f^{-1}[I_{\BS}(X)],
    \label{E:twocopy}       \\
    \overline{C_+}(f^{-1}[X])
     & =f^{-1}[D_Q(X)].
    \label{E:twocopyupper}
  \end{align}

  For~\eqref{E:twocopy}, suppose
  $(x,j)\in I_{\CS}(f^{-1}[X])$.
  Then there exists $C\in\CS$ such that
  \begin{align*}
    (x,j)\in C\subseteq f^{-1}[X].
  \end{align*}
  Consequently, $x\in f[C]\subseteq X$.
  Note that $f[S\times\{j\}]=S$,
  $f[W\times\{j\}]=W$, and $f[T_{y,j}]=W$.
  Thus, by~\eqref{E:twocopyblocks}, either
  $f[C]\in\BS$ or $f[C]=W$.
  In the former case, $x\in I_{\BS}(X)$.
  In the latter case, $X=W$, and hence
  $x\in I_{\BS}(X)$, since $\BS$ covers $W$.
  Thus
  \begin{align*}
    I_{\CS}(f^{-1}[X])
    \subseteq f^{-1}[I_{\BS}(X)].
  \end{align*}
  Conversely, let
  $(x,j)\in f^{-1}[I_{\BS}(X)]$.
  Then there exists $S\in\BS$ such that
  $x\in S\subseteq X$.
  By~\eqref{E:twocopyblocks},
  $S\times\{j\}\in\CS$, and
  \begin{align*}
    (x,j)\in S\times\{j\}\subseteq f^{-1}[X].
  \end{align*}
  Hence $(x,j)\in I_{\CS}(f^{-1}[X])$.
  This establishes~\eqref{E:twocopy}.

  For~\eqref{E:twocopyupper}, we first establish that,
  for every $(x,j)\in U$,
  \begin{align}
    N_{\CS}((x,j))=Q(x)\times\{j\}.
    \label{E:twocopyN}
  \end{align}
  Let $C\in\CS$ be such that $(x,j)\in C$.
  We show that $Q(x)\times\{j\}\subseteq C$.
  If $C=S\times\{j\}$ for some $S\in\BS$, then
  $x\in S$, and by the $Q$-upward closedness of $S$,
  we have $Q(x)\subseteq S$.
  If $C=W\times\{j\}$, the required inclusion is
  immediate.
  If $C=T_{y,j}$ for some $y\in W$, then
  $x\in Q(y)$, and by transitivity of $Q$,
  $Q(x)\subseteq Q(y)$. Hence
  $Q(x)\times\{j\}\subseteq T_{y,j}$.
  Finally, if $C=T_{y,1-j}$ for some $y\in W$, then
  $Q(x)\times\{j\}\subseteq W\times\{j\}
    \subseteq T_{y,1-j}$.
  Thus, every block of $\CS$ containing $(x,j)$
  contains $Q(x)\times\{j\}$, and hence
  \begin{align*}
    Q(x)\times\{j\}\subseteq N_{\CS}((x,j)).
  \end{align*}

  For the reverse inclusion, note that, by reflexivity
  of $Q$, both $W\times\{j\}$ and $T_{x,j}$ are
  members of $\CS$ containing $(x,j)$. Consequently,
  \begin{align*}
    N_{\CS}((x,j))
    \subseteq (W\times\{j\})\cap T_{x,j}
    =Q(x)\times\{j\}.
  \end{align*}
  This establishes~\eqref{E:twocopyN}.

  Using~\eqref{E:Cplusid} and~\eqref{E:twocopyN},
  we obtain
  \begin{align*}
    \overline{C_+}(f^{-1}[X])
     & =\bigcup_{(x,j)\in f^{-1}[X]}
    N_{\CS}((x,j))                        \\
     & =\bigcup_{\substack{x\in X         \\j\in\{0,1\}}}
    (Q(x)\times\{j\})                     \\
     & =\left(\bigcup_{x\in X}Q(x)\right)
    \times\{0,1\}                         \\
     & =D_Q(X)\times\{0,1\}               \\
     & =f^{-1}[D_Q(X)].
  \end{align*}
  Hence~\eqref{E:twocopyupper} holds.
  It follows from~\eqref{E:twocopy}
  and~\eqref{E:twocopyupper} that $f$ is a
  bounded morphism.

  Finally, if $W$ is finite, then $|U|=2|W|$,
  so $(U,\CS)$ is a finite covering space.
\end{proof}

We now construct the canonical model for $\Hp$
and apply Lemma~\ref{L:twocopy} to establish
strong completeness.

\begin{theorem}[Soundness and Strong Completeness]
  \label{T:Cplus}
  For every $\Gamma\cup\{\varphi\}\subseteq\Lang$,
  \begin{align}
    \Gamma\vdash_{\Hp}\varphi
    \quad\Longleftrightarrow\quad
    \Gamma\models_{C_+}\varphi.
    \label{E:Cpluscomp}
  \end{align}
\end{theorem}

\begin{proof}
  Soundness follows from Lemma~\ref{L:Hpsound}.
  For strong completeness, let
  $W:=\MCS_{\Hp}$ be the set of all
  $\Hp$-maximal consistent sets.
  For every $\alpha\in\Lang$, put
  \begin{align*}
    \widehat\alpha:=\{\Delta\in W:\alpha\in\Delta\}.
  \end{align*}
  By Lemma~\ref{L:Hpsound}, $\nvdash_{\Hp}\bot$,
  and hence $W\ne\varnothing$.

  Define a relation $R$ on $W$ by
  \begin{align}
    \Delta R\Theta
    \quad\Longleftrightarrow\quad
    \{\alpha\in\Lang:\tu\alpha\in\Delta\}
    \subseteq\Theta.
    \label{E:pluscanonrel}
  \end{align}
  Since the axiom schemes (K$_\tu$), (T$_\tu$),
  (4$_\tu$) and the rule (Nec$_\tu$) are available
  in $\Hp$, the standard results concerning
  canonical relations for normal modal operators
  give that $R$ is a preorder and, for every
  $\Delta\in W$ and $\alpha\in\Lang$,
  \begin{align}
    \td\alpha\in\Delta
    \quad\Longleftrightarrow\quad
    \exists\Theta\in W\;
    (\Delta R\Theta\text{ and }\alpha\in\Theta).
    \label{E:Cplusexist}
  \end{align}

  Put $Q:=R^{-1}$ and define
  \begin{align}
    \BS:=\{\widehat{\lo\alpha}:
    \alpha\in\Lang,\
    \widehat{\lo\alpha}\ne\varnothing\}.
    \label{E:plusB}
  \end{align}
  By axiom~\eqref{Ax:2}, $\widehat{\lo\top}=W$,
  and hence $\BS$ is a covering of $W$.
  Further, every member of $\BS$ is
  $Q$-upward closed.
  Indeed, suppose $\Theta\in\widehat{\lo\alpha}$
  and $\Theta Q\Delta$.
  Then $\lo\alpha\in\Theta$ and $\Delta R\Theta$.
  By~\eqref{E:Cplusexist}, $\td\lo\alpha\in\Delta$.
  Axiom~\eqref{Ax:plusI} gives $\lo\alpha\in\Delta$,
  that is, $\Delta\in\widehat{\lo\alpha}$.

  We next establish the following identities
  for every $\psi\in\Lang$:
  \begin{align}
    I_{\BS}(\widehat\psi)
     & =\widehat{\lo\psi},
    \label{E:pluscanonlower} \\
    D_Q(\widehat\psi)
     & =\widehat{\td\psi}.
    \label{E:pluscanonupper}
  \end{align}

  For~\eqref{E:pluscanonlower}, suppose
  $\Delta\in\widehat{\lo\psi}$.
  Then $\widehat{\lo\psi}\in\BS$ and,
  by axiom~\eqref{Ax:4},
  \begin{align*}
    \Delta\in\widehat{\lo\psi}
    \subseteq\widehat\psi.
  \end{align*}
  Thus $\Delta\in I_{\BS}(\widehat\psi)$.

  Conversely, suppose
  $\Delta\in I_{\BS}(\widehat\psi)$.
  Then there exists $\alpha\in\Lang$ such that
  \begin{align*}
    \Delta\in\widehat{\lo\alpha}
    \subseteq\widehat\psi.
  \end{align*}
  By the properties of maximal consistent sets,
  \begin{align*}
     & \vdash_{\Hp}\lo\alpha\rightarrow\psi.
  \end{align*}
  Applying rule $\mathrm{RM}_{\square}$ and
  using axiom~\eqref{Ax:5}, we obtain
  \begin{align*}
     & \vdash_{\Hp}\lo\alpha\rightarrow\lo\psi.
  \end{align*}
  Since $\lo\alpha\in\Delta$, it follows that
  $\lo\psi\in\Delta$, that is,
  $\Delta\in\widehat{\lo\psi}$.
  This establishes~\eqref{E:pluscanonlower}.

  For~\eqref{E:pluscanonupper}, by
  \eqref{E:plusDQ}, the definition of $Q$,
  and~\eqref{E:Cplusexist}, we have
  \begin{align*}
    \Delta\in D_Q(\widehat\psi)
     & \iff\exists\Theta\in W\;
    (\psi\in\Theta\text{ and }\Theta Q\Delta) \\
     & \iff\exists\Theta\in W\;
    (\Delta R\Theta\text{ and }\psi\in\Theta) \\
     & \iff\td\psi\in\Delta                   \\
     & \iff\Delta\in\widehat{\td\psi}.
  \end{align*}
  Hence~\eqref{E:pluscanonupper} also holds.

  Consider the model $\mathfrak M_0:=(W,I_{\BS},D_Q,V_0)$,
  where $V_0(p):=\widehat p$ for every propositional
  variable $p$, and $\lo$ and $\td$ are interpreted by
  $I_{\BS}$ and $D_Q$, respectively.
  By the definition of $V_0$, the Boolean properties
  of maximal consistent sets, and
  identities~\eqref{E:pluscanonlower}
  and~\eqref{E:pluscanonupper}, induction on the
  structure of $\alpha$ gives
  \begin{align}
    \truth{\alpha}_{\mathfrak M_0}
    =\widehat\alpha
    \qquad(\alpha\in\Lang).
    \label{E:pluscanontruth}
  \end{align}

  By Lemma~\ref{L:twocopy}, there exist a
  covering space $(U,\CS)$ and a surjective
  bounded morphism
  \begin{align*}
    f:(U,I_{\CS},\overline{C_+})
    \longrightarrow (W,I_{\BS},D_Q).
  \end{align*}
  Define a covering model
  $\mathfrak M:=(U,\CS,V)$ by putting
  $V(p):=f^{-1}[V_0(p)]$ for every
  $p\in\mathsf{Prop}$.
  Then $f$ is a surjective bounded morphism
  from $\mathfrak M$ under $C_+$ semantics
  to $\mathfrak M_0$.

  Finally, suppose $\Gamma\nvdash_{\Hp}\varphi$.
  Extend $\Gamma\cup\{\neg\varphi\}$ to an
  $\Hp$-maximal consistent set $\Delta\in W$.
  By~\eqref{E:pluscanontruth},
  $\Gamma\cup\{\neg\varphi\}$ is satisfiable
  in $\mathfrak M_0$.
  Hence, by Lemma~\ref{L:bmtruth}, it is satisfiable
  in $\mathfrak M$ under $C_+$ semantics.
  Consequently, $\Gamma\not\models_{C_+}\varphi$,
  establishing strong completeness.
\end{proof}

\subsection{Finite-Model Property and Decidability}\label{S:plusfmp}

We now combine filtration of the canonical model with
Lemma~\ref{L:twocopy} to obtain finite countermodels
under $C_+$ semantics.

\begin{theorem}\label{T:fmpplus}
  Let $\varphi\in\Lang$ have $n$ distinct subformulas,
  after expanding all defined connectives.
  If $\nvdash_{\Hp}\varphi$, then $\varphi$ has a
  countermodel under $C_+$ semantics with at most
  $2^{n+1}$ points. Consequently,
  $\operatorname{Log}(C_+)$ has the finite-model
  property and is decidable.
\end{theorem}

\begin{proof}
  Consider the canonical model
  $\mathfrak M_0=(W,I_{\BS},D_Q,V_0)$ constructed
  in the proof of Theorem~\ref{T:Cplus}, where
  $Q=R^{-1}$.
  Let $\Sigma$ be the set of subformulas of
  $\varphi$ after expanding all defined connectives.
  Define an equivalence relation $\sim$ on $W$ by
  \begin{align*}
    \Delta\sim\Theta
    \quad\Longleftrightarrow\quad
    \Delta\cap\Sigma=\Theta\cap\Sigma.
  \end{align*}
  Writing $[\Delta]$ for the equivalence class
  of $\Delta$, put
  $W_f:=\{[\Delta]:\Delta\in W\}$.
  Clearly, $|W_f|\leq 2^n$.

  Define a relation $R_0$ on $W_f$ by
  \begin{align*}
    [\Delta]R_0[\Theta]
    \quad\Longleftrightarrow\quad
    \exists\Delta'\in[\Delta]\,
    \exists\Theta'\in[\Theta]\,
    (\Delta'R\Theta').
  \end{align*}
  Let $R_f$ be the reflexive transitive closure
  of $R_0$, and put $Q_f:=R_f^{-1}$.

  For each $\lo\beta\in\Sigma$, define
  $S_\beta:=\{[\Delta]:\lo\beta\in\Delta\}$,
  and put
  \begin{align*}
    \BS_f:=\{W_f\}\cup
    \{S_\beta:\lo\beta\in\Sigma,\
    S_\beta\ne\varnothing\}.
  \end{align*}
  By the definition of $\sim$, each $S_\beta$
  is well-defined. Since $\widehat{\lo\beta}$
  is $Q$-upward closed, as established in the
  proof of Theorem~\ref{T:Cplus}, $S_\beta$
  is $R_0^{-1}$-upward closed and hence
  $Q_f$-upward closed. Thus $\BS_f$ is a
  covering of $W_f$ consisting of $Q_f$-upward
  closed sets.

  Let $\mathfrak M_f:=(W_f,I_{\BS_f},D_{Q_f},V_f)$,
  where
  \begin{align*}
    V_f(p):=
    \begin{cases}
      \{[\Delta]:p\in\Delta\},
       & \text{if }p\in\Sigma, \\
      \varnothing,
       & \text{otherwise}.
    \end{cases}
  \end{align*}
  We show by induction on the structure of formulas
  in $\Sigma$ that
  \begin{align}
    [\Delta]\in\truth{\alpha}_{\mathfrak M_f}
    \quad\Longleftrightarrow\quad
    \alpha\in\Delta.
    \label{E:plusfiltration}
  \end{align}
  The atomic and Boolean cases are immediate.

  Suppose $\lo\alpha\in\Sigma$.
  If $\lo\alpha\in\Delta$, then $[\Delta]\in S_\alpha$.
  By axiom~\eqref{Ax:4} and the induction hypothesis,
  $S_\alpha\subseteq\truth{\alpha}_{\mathfrak M_f}$.
  Hence
  $[\Delta]\in I_{\BS_f}
    (\truth{\alpha}_{\mathfrak M_f})$.

  Conversely, suppose
  $[\Delta]\in I_{\BS_f}
    (\truth{\alpha}_{\mathfrak M_f})$.
  If the witnessing block is $S_\beta$, then
  \begin{align*}
    [\Delta]\in S_\beta
    \subseteq\truth{\alpha}_{\mathfrak M_f}.
  \end{align*}
  By the induction hypothesis,
  $\widehat{\lo\beta}\subseteq\widehat\alpha$,
  so $\vdash_{\Hp}\lo\beta\rightarrow\alpha$.
  Monotonicity and axiom~\eqref{Ax:5} yield
  $\vdash_{\Hp}\lo\beta\rightarrow\lo\alpha$.
  Since $\lo\beta\in\Delta$, we obtain
  $\lo\alpha\in\Delta$.
  If the witnessing block is $W_f$, then
  $\widehat\alpha=W$ by the induction hypothesis.
  Consequently, $\vdash_{\Hp}\alpha$, and hence
  $\vdash_{\Hp}\lo\alpha$, giving
  $\lo\alpha\in\Delta$.

  Next, suppose $\td\alpha\in\Sigma$.
  If $\td\alpha\in\Delta$, the canonical existence
  property~\eqref{E:Cplusexist} yields some
  $\Theta\in W$ such that $\Delta R\Theta$ and
  $\alpha\in\Theta$.
  Thus $[\Delta]R_f[\Theta]$, and the induction
  hypothesis gives
  $[\Theta]\in\truth{\alpha}_{\mathfrak M_f}$.
  Since $Q_f=R_f^{-1}$, we obtain
  $[\Delta]\in D_{Q_f}
    (\truth{\alpha}_{\mathfrak M_f})$.

  Conversely, suppose $\td\alpha\notin\Delta$.
  By transitivity of $R$ and the canonical
  existence property~\eqref{E:Cplusexist},
  $\td\alpha\notin\Theta$ whenever
  $\Delta R\Theta$.
  Since $\td\alpha\in\Sigma$, the absence of
  $\td\alpha$ is preserved under $\sim$ and
  therefore propagates along every finite
  $R_0$-path starting at $[\Delta]$.
  Consequently, for every $[\Theta]$ with
  $[\Delta]R_f[\Theta]$, we have
  $\td\alpha\notin\Theta$.
  By reflexivity of $R$, it follows that
  $\alpha\notin\Theta$.
  The induction hypothesis now gives
  $[\Theta]\notin\truth{\alpha}_{\mathfrak M_f}$.
  Hence
  $[\Delta]\notin D_{Q_f}
    (\truth{\alpha}_{\mathfrak M_f})$.
  This completes the induction.

  Since $\nvdash_{\Hp}\varphi$, there exists
  $\Delta\in W$ such that $\neg\varphi\in\Delta$.
  By~\eqref{E:plusfiltration},
  $[\Delta]\notin\truth{\varphi}_{\mathfrak M_f}$.
  Lemma~\ref{L:twocopy} yields a covering space
  with $2|W_f|\leq 2^{n+1}$ points and a surjective
  bounded morphism onto $(W_f,I_{\BS_f},D_{Q_f})$.
  Pulling back the valuation $V_f$ and applying
  Lemma~\ref{L:bmtruth}, we obtain a countermodel
  for $\varphi$ under $C_+$ semantics with at most
  $2^{n+1}$ points.

  Thus $\operatorname{Log}(C_+)$ has the finite-model
  property. Moreover, exhaustive search over covering
  models with at most $2^{n+1}$ points, considering
  valuations of only the propositional variables
  occurring in $\varphi$, decides its validity under
  $C_+$ semantics.
\end{proof}

\section{Modal Logics for the Nondual Systems
  \texorpdfstring{$C_-$ and $C_@$}{C- and C@}}
\label{S:minus}

We next consider the nondual systems $C_-$ and $C_@$.
While the upper approximation operator of $C_+$
is defined using the intersection neighborhoods
$N_{\CS}(x)$, those of $C_-$ and $C_@$ are defined
using the friend sets $F_{\CS}(x)$.
To obtain deductive systems for these two covering
systems, we examine certain conditions on the
blocks of a covering space that relate their
lower and upper approximation operators.

\subsection{Block Witnesses and Axiom Schemes}\label{S:minusataxioms}

The following satisfaction clauses make explicit
the block witnesses required by the upper operators.

\begin{lemma}[Block Witnesses for Upper Operators]
  \label{L:upperblocks}
  Let $\mathfrak M=(W,\CS,V)$ be a covering model,
  $x\in W$, and $\psi\in\Lang$.
  Put $X_i:=\truth{\psi}_{\mathfrak M}^{C_i}$
  for $i\in\{-,@\}$. Then
  \begin{align}
    \mathfrak M,x\models_{C_-}\td\psi
     & \iff
    \exists w\in X_-\;
    \exists C\in\CS\;
    \bigl(\{w,x\}\subseteq C\bigr),
    \label{E:minusblock} \\
    \mathfrak M,x\models_{C_@}\td\psi
     & \iff
    \begin{aligned}[t]
       & x\in I_{\CS}(X_@)
      \quad\text{or}                              \\
       & \exists w\in X_@\setminus I_{\CS}(X_@)\;
      \exists C\in\CS\;
      \bigl(\{w,x\}\subseteq C\bigr).
    \end{aligned}
    \label{E:atblock}
  \end{align}
\end{lemma}

\begin{proof}
  For every $X\subseteq W$, the definition of
  the friend set gives
  \begin{align*}
    x\in\bigcup_{w\in X}F_{\CS}(w)
     & \iff
    \exists w\in X\;
    \exists C\in\CS\;
    \bigl(\{w,x\}\subseteq C\bigr).
  \end{align*}
  Apply this equivalence to $X_-$ for $C_-$,
  and to $X_@\setminus I_{\CS}(X_@)$ for $C_@$,
  using the definitions of their upper operators.
\end{proof}

To treat the two upper operators uniformly,
fix $i\in\{-,@\}$ and introduce the abbreviations
\begin{align}
  e_-(\beta) & :=\beta,
             &
  e_@(\beta) & :=\beta\land\neg\lo\beta,
  \notag                                  \\
  t_-(\psi)  & :=\td\psi,
             &
  t_@(\psi)  & :=\td\psi\land\neg\lo\psi.
  \label{E:etdef}
\end{align}
In any covering model $\mathfrak M=(W,\CS,V)$,
Lemma~\ref{L:upperblocks} gives the following common
witness condition: if $x$ satisfies $t_i(\psi)$,
some block contains both $x$ and a point satisfying
$e_i(\psi)$.

The same lemma shows that if a block contains
a point satisfying $e_i(\beta)$, every point of
that block satisfies $\td\beta$.
Thus, for every $C\in\CS$ and $\beta\in\Lang$,
\begin{align}
  C\cap\truth{e_i(\beta)}_{\mathfrak M}^{C_i}
  =\varnothing
  \quad\text{or}\quad
  C\subseteq\truth{\td\beta}_{\mathfrak M}^{C_i}.
  \label{E:dichot}
\end{align}
We call this the \emph{block dichotomy}.

To express its two alternatives, put
\begin{align}
  \sigma_i^0(\beta) & :=\neg e_i(\beta),
                    &
  \sigma_i^1(\beta) & :=\td\beta.
  \label{E:sigmadef}
\end{align}
For a fixed list $\beta_1,\ldots,\beta_k\in\Lang$
and a tuple
$\varepsilon=(\varepsilon_1,\ldots,\varepsilon_k)
  \in\{0,1\}^k$, write
\begin{align}
  \gamma^i_\varepsilon
  :=\bigwedge_{j=1}^{k}
  \sigma_i^{\varepsilon_j}(\beta_j),
  \label{E:gammadef}
\end{align}
with $\gamma^i_\varnothing:=\top$ when $k=0$.
The dependence of $\gamma^i_\varepsilon$ on the fixed
list $\beta_1,\ldots,\beta_k$ is suppressed
in the notation.

For a given block $C\in\CS$ and the fixed list
$\beta_1,\ldots,\beta_k$, applying~\eqref{E:dichot}
to each $\beta_j$ yields a tuple
$\varepsilon\in\{0,1\}^k$ such that
\begin{align*}
  C\subseteq
  \truth{\gamma^i_\varepsilon}_{\mathfrak M}^{C_i}.
\end{align*}
We use these formulas to express the block conditions
in the following modal systems.

\begin{definition}[Modal Systems for $C_-$ and $C_@$]
  \label{D:Hma}
  For $i\in\{-,@\}$, let $\Hi$ be the extension
  of $\Hc$ by the axiom schemes
  \begin{align}
     & \neg\td\bot
    \tag{$N_{\tu}$}\label{Ax:15}          \\
     & \lo\alpha\rightarrow
    \bigl(
    \lo(\alpha\land\sigma_i^0(\beta))
    \lor
    \lo(\alpha\land\sigma_i^1(\beta))
    \bigr)
    \tag{$\mathrm{Split}_i$}\label{Ax:16} \\
     & t_i(\psi)\rightarrow
    \bigvee_{\varepsilon\in\{0,1\}^k}
    \bigl(
    \lo\gamma^i_\varepsilon\land
    \td(e_i(\psi)\land\lo\gamma^i_\varepsilon)
    \bigr).
    \tag{$\mathrm{W}_i^k$}\label{Ax:17}
  \end{align}
  Here $\alpha,\beta,\psi$ range over $\Lang$.
  Scheme~\eqref{Ax:17} is included for every
  integer $k\geq0$ and every list
  $\beta_1,\ldots,\beta_k\in\Lang$, with
  $\gamma^i_\varepsilon$ defined
  by~\eqref{E:gammadef}.
  The system $\Ha$ additionally contains
  \begin{align}
     & \lo\psi\rightarrow\td\psi.
    \tag{$\mathrm{I}_@$}\label{Ax:18}
  \end{align}
  The inference rules are those of $\Hc$.
\end{definition}

Scheme~\eqref{Ax:16} says that whenever $\lo\alpha$
holds, it can be strengthened by adjoining either
$\sigma_i^0(\beta)$ or $\sigma_i^1(\beta)$
inside the lower modality.

Scheme~\eqref{Ax:17} concerns an arbitrary finite list
$\beta_1,\ldots,\beta_k$.
Whenever $t_i(\psi)$ holds at $x$, it requires
a tuple $\varepsilon\in\{0,1\}^k$ and a point $y$
sharing a covering block with $x$ such that
$x$ satisfies $\lo\gamma^i_\varepsilon$ and
$y$ satisfies $e_i(\psi)\land\lo\gamma^i_\varepsilon$.
The point $y$ provides a witness for the upper
approximation of $e_i(\psi)\land\lo\gamma^i_\varepsilon$ at $x$.

For $k=0$, using axiom~\eqref{Ax:2} and replacement, scheme~\eqref{Ax:17} is equivalent to
\begin{align}
  t_i(\psi)\rightarrow\td e_i(\psi).
  \tag{$\mathrm{W}_i^0$}\label{Ax:19}
\end{align}
Although derivable from the $k=1$ instance of
axiom~\eqref{Ax:17} with $\beta_1=\bot$, using
axioms~\eqref{Ax:4} and~\eqref{Ax:15}, we state
it separately for ease of reference.

We next establish soundness using the block
descriptions in Lemma~\ref{L:upperblocks}.

\begin{theorem}[Soundness]
  \label{T:masound}
  For $i\in\{-,@\}$, every theorem of $\Hi$
  is valid under $C_i$-semantics.
\end{theorem}

\begin{proof}
  The common core $\Hc$ is sound for covering-interior
  semantics. We verify the additional axiom schemes;
  the standard arguments for preservation of validity
  by the inference rules and induction on proof length
  are omitted.

  Fix $i\in\{-,@\}$ and a covering model $\mathfrak M=(W,\CS,V)$.
  Schemes~\eqref{Ax:15} and~\eqref{Ax:18} follow
  directly from
  \begin{align*}
    \overline{C_i}(\varnothing)=\varnothing,
    \qquad
    I_{\CS}(X)\subseteq\overline{C_@}(X).
  \end{align*}

  For~\eqref{Ax:16}, suppose
  $\mathfrak M,x\models_{C_i}\lo\alpha$.
  Choose $C\in\CS$ with
  $x\in C\subseteq\truth{\alpha}_{\mathfrak M}^{C_i}$.
  By~\eqref{E:dichot}, either $\neg e_i(\beta)$
  or $\td\beta$ holds throughout $C$.
  Thus, for some $j\in\{0,1\}$,
  \begin{align*}
    C\subseteq
    \truth{\sigma_i^j(\beta)}_{\mathfrak M}^{C_i}.
  \end{align*}
  Together with the choice of $C$, this gives
  \begin{align*}
    x\in C
     & \subseteq
    \truth{\alpha}_{\mathfrak M}^{C_i}
    \cap
    \truth{\sigma_i^j(\beta)}_{\mathfrak M}^{C_i} \\
     & =
    \truth{\alpha\land\sigma_i^j(\beta)}
    _{\mathfrak M}^{C_i}.
  \end{align*}

  Hence
  $\mathfrak M,x\models_{C_i}
    \lo(\alpha\land\sigma_i^j(\beta))$,
  which gives the required disjunction.

  For~\eqref{Ax:17}, fix a list
  $\beta_1,\ldots,\beta_k$ and suppose
  $\mathfrak M,x\models_{C_i}t_i(\psi)$.
  By Lemma~\ref{L:upperblocks}, there are
  $C\in\CS$ and $y\in C$ such that $x\in C$
  and $\mathfrak M,y\models_{C_i}e_i(\psi)$.
  Applying~\eqref{E:dichot} to each $\beta_j$
  gives $\varepsilon\in\{0,1\}^k$ with
  \begin{align*}
    C\subseteq
    \truth{\gamma^i_\varepsilon}_{\mathfrak M}^{C_i}.
  \end{align*}
  For $k=0$, this inclusion holds with
  $\gamma^i_\varnothing=\top$.
  Since $x,y\in C$, both points satisfy
  $\lo\gamma^i_\varepsilon$.

  Put
  \begin{align*}
    D:=
    \truth{e_i(\psi)\land\lo\gamma^i_\varepsilon}
    _{\mathfrak M}^{C_i}.
  \end{align*}
  Then $y\in D$. Since
  $\mathfrak M,x\models_{C_i}\lo\gamma^i_\varepsilon$,
  to establish the $\varepsilon$-disjunct
  of~\eqref{Ax:17}, it remains to prove
  \begin{align*}
     & \mathfrak M,x\models_{C_i}
    \td\bigl(e_i(\psi)\land\lo\gamma^i_\varepsilon\bigr).
  \end{align*}
  By the definition of $D$ and the satisfaction clause
  for $\td$, this is equivalent to
  $x\in\overline{C_i}(D)$.

  For $i=-$, this follows immediately
  from~\eqref{E:minusblock}, since $\{x,y\}\subseteq C$
  and $y\in D$.

  For $i=@$, put
  $X:=\truth{\psi}_{\mathfrak M}^{C_@}$.
  By the definition of $e_@(\psi)$,
  $D\subseteq X\setminus I_{\CS}(X)$.
  Since $D\subseteq X$, monotonicity gives
  $I_{\CS}(D)\subseteq I_{\CS}(X)$.
  Also, $I_{\CS}(D)\subseteq D$ by definition.
  As $D\subseteq X\setminus I_{\CS}(X)$, we obtain
  \begin{align*}
    I_{\CS}(D)
    \subseteq I_{\CS}(X)\cap D
    =\varnothing.
  \end{align*}
  Thus $y\in D\setminus I_{\CS}(D)$, and
  \eqref{E:atblock} gives
  $x\in\overline{C_@}(D)$.

  Consequently, in both cases,
  \begin{align*}
     & \mathfrak M,x\models_{C_i}
    \lo\gamma^i_\varepsilon\land
    \td\bigl(e_i(\psi)\land\lo\gamma^i_\varepsilon\bigr).
  \end{align*}
  Thus the $\varepsilon$-disjunct of axiom~\eqref{Ax:17}
  holds at $x$, completing the verification.
\end{proof}

\subsection{Derived Modal Principles}\label{S:derivedprinciples}

The canonical construction requires upper monotonicity
for $C_-$ and a restricted form of it for $C_@$.
Both are consequences of the witness schemes.

\begin{lemma}[Derived Monotonicity Rules]
  \label{L:uppermon}
  The rule $\mathrm{RM}_{\td}$ is derivable in $\Hm$.
  In $\Ha$, the following restricted rule is derivable:
  \begin{align}
     & \frac{\alpha\rightarrow\beta
      \qquad\neg\lo\beta}
    {\td\alpha\rightarrow\td\beta}.
    \tag{$\mathrm{RM}_{\td}^{0}$}
    \label{E:monat}
  \end{align}
  Consequently, for each $i\in\{-,@\}$,
  the following rule is derivable in $\Hi$:
  \begin{align}
     & \frac{\alpha\rightarrow\beta}
    {\td(e_i(\psi)\land\alpha)
      \rightarrow\td(e_i(\psi)\land\beta)}.
    \tag{$\mathrm{RM}_{\td}^{e_i}$}
    \label{E:bmonat}
  \end{align}
\end{lemma}

\begin{proof}
  Fix $i\in\{-,@\}$ and suppose
  $\vdash_{\Hi}\alpha\rightarrow\beta$.
  For $i=@$, suppose additionally that
  $\vdash_{\Ha}\neg\lo\beta$. By $\mathrm{RM}_{\square}$
  and propositional reasoning, $\vdash_{\Ha}\neg\lo\alpha$
  as well. Thus, in either
  case, propositional reasoning and definitions~\eqref{E:etdef}
  and~\eqref{E:sigmadef} give
  \begin{align*}
    \vdash_{\Hi}t_i(\alpha)       & \leftrightarrow\td\alpha, \\
    \vdash_{\Hi}e_i(\alpha)       & \leftrightarrow\alpha,    \\
    \vdash_{\Hi}\sigma_i^0(\beta) & \leftrightarrow\neg\beta.
  \end{align*}
  Taking $k=1$, $\psi=\alpha$ and $\beta_1=\beta$
  in axiom~\eqref{Ax:17} and using replacement yields
  \begin{multline*}
    \vdash_{\Hi}\td\alpha\rightarrow
    \Bigl(\bigl(\lo\neg\beta\land
      \td(\alpha\land\lo\neg\beta)\bigr)\\
    \lor\bigl(\lo\td\beta\land
      \td(\alpha\land\lo\td\beta)\bigr)\Bigr).
  \end{multline*}
  By the premise $\vdash_{\Hi}\alpha\rightarrow\beta$
  and axiom~\eqref{Ax:4}, we have
  $\vdash_{\Hi}(\alpha\land\lo\neg\beta)\leftrightarrow\bot$.
  Rule $\mathrm{RE}_{\td}$ and axiom~\eqref{Ax:15}
  therefore give
  $\vdash_{\Hi}\neg\td(\alpha\land\lo\neg\beta)$.
  The first disjunct is thus refutable, and the remaining
  disjunct yields $\vdash_{\Hi}\td\alpha\rightarrow\lo\td\beta$.
  Axiom~\eqref{Ax:4} then gives
  $\vdash_{\Hi}\td\alpha\rightarrow\td\beta$.
  This proves $\mathrm{RM}_{\td}$ in $\Hm$ and
  rule~\eqref{E:monat} in $\Ha$.

  For rule~\eqref{E:bmonat}, suppose
  $\vdash_{\Hi}\alpha\rightarrow\beta$.
  Propositional reasoning gives
  \begin{align*}
     & \vdash_{\Hi}
    (e_i(\psi)\land\alpha)
    \rightarrow(e_i(\psi)\land\beta).
  \end{align*}
  When $i=-$, applying $\mathrm{RM}_{\td}$
  immediately gives the required conclusion.

  When $i=@$, we must also verify the second
  premise of rule~\eqref{E:monat} for the target formula
  $e_@(\psi)\land\beta$.
  Lemma~\ref{L:corederiv} gives
  \begin{align*}
     & \vdash_{\Hc}
    \neg\lo(\beta\land\psi\land\neg\lo\psi).
  \end{align*}
  Since $e_@(\psi)=\psi\land\neg\lo\psi$,
  reordering the conjuncts and applying
  $\mathrm{RE}_{\square}$ yields
  \begin{align*}
     & \vdash_{\Ha}
    \neg\lo(e_@(\psi)\land\beta).
  \end{align*}
  Both premises of rule~\eqref{E:monat} are therefore
  available, with
  $e_@(\psi)\land\alpha$ and
  $e_@(\psi)\land\beta$ in place of
  $\alpha$ and $\beta$, respectively.
  Applying that rule gives
  \begin{align*}
     & \vdash_{\Ha}
    \td(e_@(\psi)\land\alpha)
    \rightarrow\td(e_@(\psi)\land\beta),
  \end{align*}
  as required.
\end{proof}

We next establish some further deductive properties of
$\td$ and its Boolean dual $\tu$.

\begin{proposition}\label{P:KTBderiv}
  The axiom schemes~(K$_\tu$), (T$_\tu$), and (B$_\tu$),
  as well as the necessitation rule~(Nec$_\tu$),
  are derivable in $\Hm$. Moreover, the axiom
  scheme~(T$_\tu$) is also derivable in $\Ha$.
\end{proposition}

\begin{proof}
  We first establish (T$_\tu$) in both $\Hm$ and $\Ha$.
  Fix $i\in\{-,@\}$.
  Taking $\alpha=\top$ and $\beta=\psi$ in
  axiom~\eqref{Ax:16}, and using axiom~\eqref{Ax:2}
  and rule $\mathrm{RE}_{\square}$, we obtain
  \begin{align*}
     & \vdash_{\Hi}
    \lo\neg e_i(\psi)\lor\lo\td\psi.
  \end{align*}
  By axiom~\eqref{Ax:4} and propositional reasoning,
  \begin{align*}
     & \vdash_{\Hi}e_i(\psi)\rightarrow\td\psi.
  \end{align*}
  For $i=-$, this gives
  $\vdash_{\Hm}\psi\rightarrow\td\psi$.
  For $i=@$, we have
  \begin{align*}
     & \vdash_{\Ha}
    (\psi\land\neg\lo\psi)\rightarrow\td\psi,
  \end{align*}
  which, together with axiom~\eqref{Ax:18}, yields
  $\vdash_{\Ha}\psi\rightarrow\td\psi$.
  Thus, by contraposition and duality, for each
  $i\in\{-,@\}$,
  \begin{align*}
     & \vdash_{\Hi}\tu\psi\rightarrow\psi.
  \end{align*}
  Hence (T$_\tu$) is derivable in both systems.

  For the remaining assertions, we work in $\Hm$.
  To derive (K$_\tu$), we first show that $\td$
  distributes over disjunction.
  Taking $k=1$, $\psi=\alpha\lor\beta$, and
  $\beta_1=\alpha$ in axiom~\eqref{Ax:17}, we obtain
  \begin{multline*}
    \vdash_{\Hm}\td(\alpha\lor\beta)\rightarrow
    \Bigl(
    \bigl(\lo\neg\alpha\land
    \td((\alpha\lor\beta)\land\lo\neg\alpha)\bigr)
    \\
    \lor
    \bigl(\lo\td\alpha\land
    \td((\alpha\lor\beta)\land\lo\td\alpha)\bigr)
    \Bigr).
  \end{multline*}
  By axiom~\eqref{Ax:4} and propositional reasoning,
  \begin{align*}
     & \vdash_{\Hm}
    ((\alpha\lor\beta)\land\lo\neg\alpha)
    \rightarrow\beta.
  \end{align*}
  Applying rule $\mathrm{RM}_{\td}$
  (Lemma~\ref{L:uppermon}), we obtain
  \begin{align*}
     & \vdash_{\Hm}
    \td((\alpha\lor\beta)\land\lo\neg\alpha)
    \rightarrow\td\beta.
  \end{align*}
  Thus, the first disjunct in the consequent of
  the above instance of axiom~\eqref{Ax:17}
  implies $\td\beta$, while the second disjunct
  implies $\td\alpha$ by axiom~\eqref{Ax:4}.
  Consequently,
  \begin{align*}
     & \vdash_{\Hm}
    \td(\alpha\lor\beta)\rightarrow
    (\td\alpha\lor\td\beta).
  \end{align*}
  The converse implication follows from rule
  $\mathrm{RM}_{\td}$ and propositional reasoning.
  Hence
  \begin{align*}
     & \vdash_{\Hm}
    \td(\alpha\lor\beta)
    \leftrightarrow(\td\alpha\lor\td\beta).
  \end{align*}
  By duality, we obtain
  \begin{align*}
     & \vdash_{\Hm}
    \tu(\alpha\land\beta)
    \leftrightarrow(\tu\alpha\land\tu\beta).
  \end{align*}
  Note that rule $\mathrm{RM}_{\tu}$ is derivable
  from rule $\mathrm{RM}_{\td}$ by contraposition
  and duality.
  Applying rule $\mathrm{RM}_{\tu}$ to the
  propositional tautology
  $((\alpha\rightarrow\beta)\land\alpha)
    \rightarrow\beta$ and using the above equivalence,
  we obtain
  \begin{align*}
     & \vdash_{\Hm}
    \tu(\alpha\rightarrow\beta)
    \rightarrow(\tu\alpha\rightarrow\tu\beta).
  \end{align*}
  This establishes (K$_\tu$).

  Next, suppose $\vdash_{\Hm}\alpha$.
  By propositional reasoning,
  $\vdash_{\Hm}\top\rightarrow\alpha$.
  Applying rule $\mathrm{RM}_{\tu}$ gives
  \begin{align*}
     & \vdash_{\Hm}\tu\top\rightarrow\tu\alpha.
  \end{align*}
  Since $\vdash_{\Hm}\tu\top$ follows from
  axiom~\eqref{Ax:15}, we obtain
  $\vdash_{\Hm}\tu\alpha$.
  Hence rule (Nec$_\tu$) is derivable in $\Hm$.

  Finally, to derive (B$_\tu$), take $k=1$,
  $\psi=\neg\td\alpha$, and $\beta_1=\alpha$
  in axiom~\eqref{Ax:17}.
  The disjunct corresponding to $\varepsilon=(1)$
  contains the conjunct
  $\td(\neg\td\alpha\land\lo\td\alpha)$.
  By axiom~\eqref{Ax:4} and propositional reasoning,
  \begin{align*}
     & \vdash_{\Hm}
    (\neg\td\alpha\land\lo\td\alpha)
    \leftrightarrow\bot.
  \end{align*}
  Applying rule $\mathrm{RE}_{\td}$ and using
  axiom~\eqref{Ax:15}, we obtain
  \begin{align*}
     & \vdash_{\Hm}
    \neg\td(\neg\td\alpha\land\lo\td\alpha).
  \end{align*}
  The disjunct corresponding to $\varepsilon=(1)$
  is therefore refutable. Since the remaining
  disjunct contains $\lo\neg\alpha$ as a conjunct,
  the above instance of axiom~\eqref{Ax:17} yields
  \begin{align*}
     & \vdash_{\Hm}
    \td\neg\td\alpha\rightarrow\lo\neg\alpha.
  \end{align*}
  By axiom~\eqref{Ax:4} and propositional reasoning,
  \begin{align*}
     & \vdash_{\Hm}
    \td\neg\td\alpha\rightarrow\neg\alpha.
  \end{align*}
  By contraposition and duality, we obtain
  \begin{align*}
     & \vdash_{\Hm}\alpha\rightarrow\tu\td\alpha,
  \end{align*}
  which establishes (B$_\tu$).
\end{proof}

The $\mathrm{KTB}$ principles derived in
Proposition~\ref{P:KTBderiv} in fact characterize
the entire $\Langu$-fragment under $C_-$ semantics.

\begin{proposition}\label{P:minusupperfragment}
  Regard $\mathrm{KTB}$ as a deductive system in
  $\Langu$, with $\tu$ as its necessity modality.
  For every $\alpha\in\Langu$,
  \begin{align*}
    \models_{C_-}\alpha
    \quad\Longleftrightarrow\quad
    \vdash_{\mathrm{KTB}}\alpha.
  \end{align*}
\end{proposition}

\begin{proof}
  The argument is analogous to that of
  Proposition~\ref{P:plusupperfragment}.
  By the definition of $\overline{C_-}$ and the
  symmetry of $R_F$, we have
  $\overline{C_-}(X)=\langle R_F\rangle X$ for
  every $X\subseteq W$. Thus $\tu$ is interpreted
  by $[R_F]$. Conversely, Lemma~\ref{L:red} shows
  that every reflexive symmetric relation arises
  as $R_F$ on a suitable covering space. The result
  follows from the soundness and completeness of
  $\mathrm{KTB}$.
\end{proof}

In contrast, the upper modality and its Boolean
dual under $C_@$ semantics are not monotonic.
The following example establishes this distinction.

\begin{example}\label{Ex:atnonmon}
  Let $W=\{a,b,c\}$ and
  $\CS=\{\{a,b\},\{b,c\}\}$.
  For $X=\{b\}$ and $Y=\{a,b\}$, we have
  $X\subseteq Y$ but
  \begin{align*}
    \overline{C_@}(X)=W,\qquad
    \overline{C_@}(Y)=Y.
  \end{align*}
  Thus $\overline{C_@}$ is not monotonic, and
  neither is its Boolean dual. More explicitly,
  with $V(p)=W\setminus Y$ and $V(q)=W\setminus X$,
  we have
  \begin{align*}
    \truth{\tu(p\land q)}_{\mathfrak M}^{C_@}
    =W\setminus Y,\qquad
    \truth{\tu q}_{\mathfrak M}^{C_@}=\varnothing,
  \end{align*}
  where $\mathfrak M=(W,\CS,V)$.
  Although $(p\land q)\rightarrow q$ is a
  propositional tautology,
  $\tu(p\land q)\rightarrow\tu q$ is not valid
  under $C_@$ semantics. Consequently,
  $\mathrm{RM}_{\tu}$ is not admissible in $\Ha$.
\end{example}

\subsection{Canonical Covering and Strong Completeness}
\label{S:macanonical}

We now establish strong completeness for both $\Hm$
and $\Ha$ by constructing canonical covering models.

Recall that, in any covering model
$\mathfrak M=(W,\CS,V)$, every block $C\in\CS$
satisfies the following conditions for each
$i\in\{-,@\}$ and $\beta\in\Lang$:
\begin{align*}
  C\subseteq\truth{\beta}_{\mathfrak M}^{C_i}
   & \quad\Longrightarrow\quad
  C\subseteq\truth{\lo\beta}_{\mathfrak M}^{C_i}, \\
  C\cap\truth{e_i(\beta)}_{\mathfrak M}^{C_i}
  \ne\varnothing
   & \quad\Longrightarrow\quad
  C\subseteq\truth{\td\beta}_{\mathfrak M}^{C_i}.
\end{align*}
The first condition follows from the satisfaction
clause for $\lo$ in Definition~\ref{D:truthset},
while the second is a reformulation of the block
dichotomy~\eqref{E:dichot}.
These two conditions motivate the following
definition of admissibility.

Fix $i\in\{-,@\}$ and put $W:=\MCS_{\Hi}$.
By Theorem~\ref{T:masound}, $\nvdash_{\Hi}\bot$, so
$W\ne\varnothing$. We use the notation
$\widehat\alpha$ as before.

\begin{definition}\label{D:admissible}
  A nonempty set $S\subseteq W$ is said to be
  \emph{admissible} if, for every $\beta\in\Lang$,
  \begin{align}
    S\subseteq\widehat\beta
     & \quad\Longrightarrow\quad
    S\subseteq\widehat{\lo\beta},
    \label{E:adm1}               \\
    S\cap\widehat{e_i(\beta)}\ne\varnothing
     & \quad\Longrightarrow\quad
    S\subseteq\widehat{\td\beta}.
    \label{E:adm2}
  \end{align}
  Let $\CS^{\Hi}$ denote the family of all admissible
  subsets of $W$.
\end{definition}

We first establish a sufficient condition for a set
of maximal consistent sets to be admissible.

\begin{lemma}\label{L:admblock}
  Let $\Delta\in W$ and let $(\alpha_n)_{n\geq0}$
  be a sequence of formulas in $\Lang$ satisfying
  the following conditions:
  \begin{enumerate}
    \item\label{I:admblock1}
          $\vdash_{\Hi}\alpha_{n+1}\rightarrow\alpha_n$
          for every $n\geq0$;

    \item\label{I:admblock2}
          $\lo\alpha_n\in\Delta$ for every $n\geq0$;

    \item\label{I:admblock3}
          for every $\beta\in\Lang$, there exist
          $n\geq0$ and $\varepsilon\in\{0,1\}$ such that
          $\vdash_{\Hi}\alpha_n\rightarrow
            \sigma_i^\varepsilon(\beta)$.
  \end{enumerate}
  Put
  \begin{align}
    \Phi   & :=\{\lo\alpha_n:n\geq0\},
           &
    S_\Phi & :=\{\Theta\in W:\Phi\subseteq\Theta\}.
    \label{E:SPhi}
  \end{align}
  Then $S_\Phi\in\CS^{\Hi}$ and
  $\Delta\in S_\Phi\subseteq\widehat{\alpha_0}$.
\end{lemma}

\begin{proof}
  By condition~\ref{I:admblock2}, $\Delta\in S_\Phi$.
  Further, axiom~\eqref{Ax:4} gives
  $S_\Phi\subseteq\widehat{\alpha_0}$.
  It remains to show that $S_\Phi$ satisfies
  conditions~\eqref{E:adm1} and~\eqref{E:adm2}.

  Suppose $S_\Phi\subseteq\widehat\beta$.
  Then $\Phi\cup\{\neg\beta\}$ is $\Hi$-inconsistent,
  and hence $\Phi\vdash_{\Hi}\beta$.
  By condition~\ref{I:admblock1} and rule
  $\mathrm{RM}_{\square}$, we have
  \begin{align*}
     & \vdash_{\Hi}
    \lo\alpha_{n+1}\rightarrow\lo\alpha_n
    \qquad(n\geq0).
  \end{align*}
  Since $\Phi\vdash_{\Hi}\beta$, it follows
  from~\eqref{E:locderiv} that
  \begin{align*}
     & \vdash_{\Hi}\lo\alpha_n\rightarrow\beta
  \end{align*}
  for some $n\geq0$.
  Applying rule $\mathrm{RM}_{\square}$ and using
  axiom~\eqref{Ax:5}, we obtain
  \begin{align*}
     & \vdash_{\Hi}\lo\alpha_n\rightarrow\lo\beta.
  \end{align*}
  Since $\lo\alpha_n\in\Phi$, every member of
  $S_\Phi$ contains $\lo\beta$.
  Thus $S_\Phi\subseteq\widehat{\lo\beta}$,
  establishing condition~\eqref{E:adm1}.

  Next, suppose
  $\Theta\in S_\Phi\cap\widehat{e_i(\beta)}$.
  By condition~\ref{I:admblock3}, there exist
  $n\geq0$ and $\varepsilon\in\{0,1\}$ such that
  \begin{align*}
     & \vdash_{\Hi}\alpha_n\rightarrow
    \sigma_i^\varepsilon(\beta).
  \end{align*}
  Since every member of $S_\Phi$ contains
  $\lo\alpha_n$, axiom~\eqref{Ax:4} gives
  \begin{align*}
    S_\Phi\subseteq
    \widehat{\sigma_i^\varepsilon(\beta)}.
  \end{align*}
  If $\varepsilon=0$, then, by~\eqref{E:sigmadef},
  $\neg e_i(\beta)\in\Theta$, contradicting
  $e_i(\beta)\in\Theta$.
  Hence $\varepsilon=1$, and consequently
  $S_\Phi\subseteq\widehat{\td\beta}$.
  This establishes condition~\eqref{E:adm2}.
  Therefore $S_\Phi\in\CS^{\Hi}$.
\end{proof}

We now use Lemma~\ref{L:admblock} to establish the
existence of admissible sets witnessing formulas
of the form $\lo\alpha$ and $t_i(\psi)$.
Since $\Lang$ is countable, fix an enumeration
$\beta_0,\beta_1,\ldots$ of its formulas.

\begin{lemma}\label{L:lowwit}
  If $\lo\alpha\in\Delta\in W$, then there exists
  $S\in\CS^{\Hi}$ such that
  $\Delta\in S\subseteq\widehat\alpha$.
  In particular, $\bigcup\CS^{\Hi}=W$.
\end{lemma}

\begin{proof}
  Put $\alpha_0:=\alpha$.
  Suppose $\alpha_n$ has been defined and
  $\lo\alpha_n\in\Delta$.
  By axiom~\eqref{Ax:16} and maximal consistency
  of $\Delta$, there exists
  $\varepsilon_n\in\{0,1\}$ such that, putting
  \begin{align*}
    \alpha_{n+1}:=
    \alpha_n\land\sigma_i^{\varepsilon_n}(\beta_n),
  \end{align*}
  we have $\lo\alpha_{n+1}\in\Delta$.

  The resulting sequence $(\alpha_n)_{n\geq0}$ satisfies the three conditions of
  Lemma~\ref{L:admblock}.
  Hence there exists $S\in\CS^{\Hi}$ such that
  $\Delta\in S\subseteq\widehat\alpha$.

  By axiom~\eqref{Ax:2}, $\lo\top\in\Delta$
  for every $\Delta\in W$.
  Taking $\alpha=\top$ shows that
  $\bigcup\CS^{\Hi}=W$.
\end{proof}

\begin{lemma}\label{L:upwit}
  If $t_i(\psi)\in\Delta\in W$, then there exist
  $S\in\CS^{\Hi}$ and $\Theta\in S$ such that
  $\Delta\in S$ and $e_i(\psi)\in\Theta$.
\end{lemma}

\begin{proof}
  Recall that $\beta_0,\beta_1,\ldots$ is a fixed
  enumeration of all formulas in $\Lang$.
  For every $k\geq0$ and every binary sequence
  $s=(s_0,\ldots,s_{k-1})\in\{0,1\}^k$, put
  \begin{align*}
    \gamma_s:=
    \bigwedge_{j=0}^{k-1}\sigma_i^{s_j}(\beta_j),
  \end{align*}
  where the empty conjunction is taken to be $\top$.
  Call $s$ \emph{good} if
  \begin{align}
    \lo\gamma_s\in\Delta
    \quad\text{and}\quad
    \td(e_i(\psi)\land\lo\gamma_s)\in\Delta.
    \label{E:good}
  \end{align}

  By axiom~\eqref{Ax:2}, we have $\lo\top\in\Delta$.
  Since $t_i(\psi)\in\Delta$, using
  axioms~\eqref{Ax:19} and~\eqref{Ax:2}
  and rule $\mathrm{RE}_{\td}$, we obtain
  $\td(e_i(\psi)\land\lo\top)\in\Delta$.
  Thus the empty sequence is good.
  Further, for every $k\geq1$, the existence of a
  good sequence of length $k$ follows from
  axiom~\eqref{Ax:17} and maximal consistency
  of $\Delta$.

  We next show that every prefix of a good sequence
  is good. Let $s$ be a good sequence and $r$ be
  a prefix of $s$. By the definition of $\gamma_s$,
  we have $\vdash_{\Hi}\gamma_s\rightarrow\gamma_r$.
  Applying rule $\mathrm{RM}_{\square}$ and
  subsequently rule~\eqref{E:bmonat}, we obtain
  \begin{align*}
     & \vdash_{\Hi}\lo\gamma_s\rightarrow\lo\gamma_r, \\
     & \vdash_{\Hi}
    \td(e_i(\psi)\land\lo\gamma_s)
    \rightarrow
    \td(e_i(\psi)\land\lo\gamma_r).
  \end{align*}
  Since $s$ satisfies~\eqref{E:good}, so does $r$.

  Let $T$ be the set of all good sequences.
  Since $T$ is closed under prefixes, it is a
  subtree of the full binary tree
  $(\{0,1\}^{<\omega},\preceq)$, where $\preceq$
  denotes the prefix ordering.
  Moreover, $T$ is infinite, as it contains a
  sequence of every finite length.
  By K\"onig's lemma, there exists an infinite
  binary sequence $s=(s_0,s_1,\ldots)$ such that
  every finite prefix of $s$ belongs to $T$.

  Put $\alpha_0:=\top$ and, for every $n\geq1$, define
  \begin{align*}
    \alpha_n:=
    \bigwedge_{j=0}^{n-1}\sigma_i^{s_j}(\beta_j).
  \end{align*}
  Since every finite prefix of $s$ is good,
  by~\eqref{E:good}, for every $n\geq0$,
  \begin{align}
    \lo\alpha_n\in\Delta
    \quad\text{and}\quad
    \td(e_i(\psi)\land\lo\alpha_n)\in\Delta.
    \label{E:branchgood}
  \end{align}
  Further, by the definition of $\alpha_n$,
  for every $n\geq0$,
  \begin{align*}
     & \vdash_{\Hi}\alpha_{n+1}\rightarrow\alpha_n, \\
     & \vdash_{\Hi}\alpha_{n+1}\rightarrow
    \sigma_i^{s_n}(\beta_n).
  \end{align*}
  Thus the sequence $(\alpha_n)_{n\geq0}$ satisfies
  all the conditions of Lemma~\ref{L:admblock}.
  Putting $\Phi:=\{\lo\alpha_n:n\geq0\}$, by
  Lemma~\ref{L:admblock} we have
  $S_\Phi\in\CS^{\Hi}$ and $\Delta\in S_\Phi$,
  where $S_\Phi$ is defined by~\eqref{E:SPhi}.

  It remains to show that $S_\Phi$ contains a
  maximal consistent set containing $e_i(\psi)$.
  For this, we show that $\Phi\cup\{e_i(\psi)\}$
  is $\Hi$-consistent.
  Suppose otherwise. Since
  $\vdash_{\Hi}\alpha_{n+1}\rightarrow\alpha_n$
  for every $n\geq0$, rule $\mathrm{RM}_{\square}$
  gives
  $\vdash_{\Hi}\lo\alpha_{n+1}\rightarrow\lo\alpha_n$.
  Hence, by~\eqref{E:locderiv}, there exists
  $n\geq0$ such that
  \begin{align*}
     & \vdash_{\Hi}
    (e_i(\psi)\land\lo\alpha_n)
    \leftrightarrow\bot.
  \end{align*}
  Applying rule $\mathrm{RE}_{\td}$ and using
  axiom~\eqref{Ax:15}, we obtain
  \begin{align*}
     & \vdash_{\Hi}
    \neg\td(e_i(\psi)\land\lo\alpha_n),
  \end{align*}
  contradicting~\eqref{E:branchgood}.
  Thus $\Phi\cup\{e_i(\psi)\}$ is $\Hi$-consistent
  and can be extended to an $\Hi$-maximal consistent
  set $\Theta$. By the definition of $S_\Phi$,
  we have $\Theta\in S_\Phi$ and $e_i(\psi)\in\Theta$,
  as required.
\end{proof}

By Lemma~\ref{L:lowwit}, $\CS^{\Hi}$ is a covering of $W$.
We now use $(W,\CS^{\Hi})$ to establish strong completeness.

\begin{theorem}[Soundness and Strong Completeness]
  \label{T:macomp}
  For each $i\in\{-,@\}$ and every
  $\Gamma\cup\{\varphi\}\subseteq\Lang$,
  \begin{align*}
    \Gamma\vdash_{\Hi}\varphi
    \quad\Longleftrightarrow\quad
    \Gamma\models_{C_i}\varphi.
  \end{align*}
\end{theorem}

\begin{proof}
  Soundness follows from Theorem~\ref{T:masound}.
  For strong completeness, consider the canonical
  covering model
  \begin{align*}
    \mathfrak M^{\Hi}:=(W,\CS^{\Hi},V),
  \end{align*}
  where $V(p):=\widehat p$ for every $p\in\mathsf{Prop}$.
  We first establish the following identities for
  the lower and upper approximation operators on
  $\widehat\psi$, for every $\psi\in\Lang$:
  \begin{align}
    I_{\CS^{\Hi}}(\widehat\psi)
     & =\widehat{\lo\psi},
    \label{E:macanonlower} \\
    \overline{C_i}(\widehat\psi)
     & =\widehat{\td\psi}.
    \label{E:macanonupper}
  \end{align}

  By Lemma~\ref{L:lowwit}, for every
  $\Delta\in\widehat{\lo\psi}$, there exists
  $S\in\CS^{\Hi}$ such that
  $\Delta\in S\subseteq\widehat\psi$.
  Hence
  $\widehat{\lo\psi}\subseteq I_{\CS^{\Hi}}(\widehat\psi)$.
  Conversely, by condition~\eqref{E:adm1}, every
  $S\in\CS^{\Hi}$ with $S\subseteq\widehat\psi$
  satisfies $S\subseteq\widehat{\lo\psi}$.
  It follows that
  $I_{\CS^{\Hi}}(\widehat\psi)\subseteq\widehat{\lo\psi}$.
  This establishes~\eqref{E:macanonlower}.

  To establish~\eqref{E:macanonupper}, put
  \begin{align*}
    Z_\psi:=
    \bigcup\{S\in\CS^{\Hi}:
    S\cap\widehat{e_i(\psi)}\ne\varnothing\}.
  \end{align*}
  By Lemma~\ref{L:upwit} and
  condition~\eqref{E:adm2}, respectively, we have
  \begin{align}
    \widehat{t_i(\psi)}
    \subseteq Z_\psi
    \subseteq\widehat{\td\psi}.
    \label{E:macanoninclusions}
  \end{align}

  For $i=-$, recall from~\eqref{E:etdef} that
  $e_-(\psi)=\psi$ and $t_-(\psi)=\td\psi$.
  By the definition of $\overline{C_-}$,
  we have $\overline{C_-}(\widehat\psi)=Z_\psi$.
  Hence~\eqref{E:macanoninclusions} gives
  \begin{align*}
    \overline{C_-}(\widehat\psi)=\widehat{\td\psi}.
  \end{align*}

  For $i=@$, recall from~\eqref{E:etdef} that
  $e_@(\psi)=\psi\land\neg\lo\psi$ and
  $t_@(\psi)=\td\psi\land\neg\lo\psi$.
  By~\eqref{E:macanonlower}, we have
  \begin{align*}
    \widehat\psi\setminus I_{\CS^{\Hi}}(\widehat\psi)
    =\widehat\psi\setminus\widehat{\lo\psi}
    =\widehat{e_@(\psi)}.
  \end{align*}
  Thus, by the definition of $\overline{C_@}$,
  \begin{align*}
    \overline{C_@}(\widehat\psi)
     & =I_{\CS^{\Hi}}(\widehat\psi)\cup Z_\psi \\
     & =\widehat{\lo\psi}\cup Z_\psi.
  \end{align*}
  Further, by axiom~\eqref{Ax:18},
  $\widehat{\lo\psi}\subseteq\widehat{\td\psi}$.
  This, together with the definition of $t_@(\psi)$
  and~\eqref{E:macanoninclusions}, gives
  \begin{align*}
    \widehat{\td\psi}
     & =\widehat{\lo\psi}\cup\widehat{t_@(\psi)} \\
     & \subseteq\widehat{\lo\psi}\cup Z_\psi     \\
     & \subseteq\widehat{\td\psi}.
  \end{align*}
  Consequently,
  \begin{align*}
    \overline{C_@}(\widehat\psi)
    =\widehat{\td\psi}.
  \end{align*}
  This establishes~\eqref{E:macanonupper} for both
  $i=-$ and $i=@$.

  Using the definition of $V$, the Boolean properties
  of maximal consistent sets, and
  identities~\eqref{E:macanonlower}
  and~\eqref{E:macanonupper}, a straightforward
  induction on the structure of $\alpha$ establishes
  the following truth lemma:
  \begin{align}
    \truth{\alpha}_{\mathfrak M^{\Hi}}^{C_i}
    =\widehat\alpha
    \qquad\text{for every }\alpha\in\Lang.
    \label{E:matruthlemma}
  \end{align}

  Now suppose $\Gamma\nvdash_{\Hi}\varphi$.
  Then $\Gamma\cup\{\neg\varphi\}$ is $\Hi$-consistent
  and hence can be extended to an $\Hi$-maximal
  consistent set $\Delta\in W$.
  By~\eqref{E:matruthlemma},
  \begin{align*}
    \mathfrak M^{\Hi},\Delta\models_{C_i}\Gamma
    \quad\text{and}\quad
    \mathfrak M^{\Hi},\Delta\not\models_{C_i}\varphi.
  \end{align*}
  Hence $\Gamma\not\models_{C_i}\varphi$,
  establishing strong completeness.
\end{proof}

The deductive systems obtained involve an infinite family
of axiom schemes. Although finite axiomatizability in
$\Lang$ remains open, the relational representations below
yield alternative deductive characterizations.

\subsection{Relational Translation and Decidability}
\label{S:minusatKDB}

We now obtain alternative deductive characterizations
of $\operatorname{Log}(C_-)$ and $\operatorname{Log}(C_@)$
in terms of $\mathrm{KDB}$ by translating formulas
of $\Lang$ into $\Langb$. The translations are based
on relational representations of the approximation
operators of these systems in terms of serial
symmetric relations.

For a symmetric binary relation $R$ on a nonempty
set $W$, recall the operator $B_R$ defined
in~\eqref{E:BRdef}. For every $X\subseteq W$, put
\begin{align}
  D_R^2(X) & :=D_R(D_R(X))=\langle R\rangle\langle R\rangle X,
  \label{E:DRdef}                                              \\
  E_R(X)   & :=B_R(X)\cup D_R^2(X\setminus B_R(X)).
  \label{E:ERdef}
\end{align}
The following lemma relates these operators to the
approximation operators of $C_-$ and $C_@$.

\begin{lemma}[Relational Representations]
  \label{L:minusatrel}
  \begin{enumerate}
    \item\label{I:minusatrel1}
          For every covering space $(W,\CS)$, there exist
          a set $W^*\supseteq W$ and a serial symmetric
          relation $R$ on $W^*$ such that, for every
          $X\subseteq W^*$,
          \begin{align}
            I_{\CS}(X\cap W)
             & =B_R(X)\cap W,
            \label{E:minusatrel1} \\
            \overline{C_-}(X\cap W)
             & =D_R^2(X)\cap W,
            \label{E:minusatrel2} \\
            \overline{C_@}(X\cap W)
             & =E_R(X)\cap W.
            \label{E:minusatrel3}
          \end{align}

    \item\label{I:minusatrel2}
          For every serial symmetric relation $R$ on
          a nonempty set $W$, the family
          $\CS_R:=\{R(x):x\in W\}$ is a covering of $W$
          such that, for every $X\subseteq W$,
          \begin{align}
            I_{\CS_R}(X)      & =B_R(X),
            \label{E:minusatrel4}          \\
            \overline{C_-}(X) & =D_R^2(X),
            \label{E:minusatrel5}          \\
            \overline{C_@}(X) & =E_R(X),
            \label{E:minusatrel6}
          \end{align}
          where the approximation operators are taken
          with respect to $\CS_R$.
  \end{enumerate}
\end{lemma}

\begin{proof}
  \eqref{I:minusatrel1}
  Let $(W,\CS)$ be a covering space.
  For each $C\in\CS$, introduce a distinct point
  $t_C\notin W$, and put
  \begin{align*}
    W^*:=W\cup\{t_C:C\in\CS\}.
  \end{align*}
  Define a binary relation $R$ on $W^*$ by
  \begin{align}
    R:=\bigcup_{C\in\CS}
    \{(x,t_C),(t_C,x):x\in C\}.
    \label{E:incidencerel}
  \end{align}
  Clearly, $R$ is symmetric. Since $\CS$ covers $W$
  and every member of $\CS$ is nonempty, $R$ is
  also serial. Moreover,
  \begin{align*}
    R(x)   & =\{t_C:C\in\CS,\ x\in C\}
    \qquad(x\in W),                    \\
    R(t_C) & =C
    \qquad(C\in\CS).
  \end{align*}

  Let $X\subseteq W^*$ and $x\in W$.
  By the definition of $B_R$ in~\eqref{E:BRdef},
  \begin{align*}
    x\in B_R(X)
     & \iff \exists C\in\CS\;
    (x\in C\subseteq X\cap W)      \\
     & \iff x\in I_{\CS}(X\cap W).
  \end{align*}
  This establishes~\eqref{E:minusatrel1}.

  Further, by~\eqref{E:DRdef}
  and the definition of $R$,
  \begin{align*}
    x\in D_R^2(X)
     & \iff \exists C\in\CS\;
    (x\in C\text{ and }
    C\cap(X\cap W)\ne\varnothing)        \\
     & \iff x\in\overline{C_-}(X\cap W),
  \end{align*}
  where the last equivalence follows from the
  definition of $\overline{C_-}$.
  Thus~\eqref{E:minusatrel2} holds.

  Put $X_0:=X\cap W$. Using~\eqref{E:minusatrel1},
  we obtain
  \begin{align*}
    (X\setminus B_R(X))\cap W
     & =(X\cap W)\setminus(B_R(X)\cap W) \\
     & =X_0\setminus I_{\CS}(X_0).
  \end{align*}
  Hence, by~\eqref{E:ERdef}, \eqref{E:minusatrel1},
  and~\eqref{E:minusatrel2}, we obtain
  \begin{align*}
    E_R(X)\cap W
     & =\bigl(B_R(X)\cup
    D_R^2(X\setminus B_R(X))\bigr)\cap W      \\
     & =(B_R(X)\cap W)\cup
    (D_R^2(X\setminus B_R(X))\cap W)          \\
     & =I_{\CS}(X_0)\cup
    \overline{C_-}((X\setminus B_R(X))\cap W) \\
     & =I_{\CS}(X_0)\cup
    \overline{C_-}(X_0\setminus I_{\CS}(X_0)) \\
     & =\overline{C_@}(X_0),
  \end{align*}
  where the last equality follows from the definitions
  of $\overline{C_-}$ and $\overline{C_@}$.
  This establishes~\eqref{E:minusatrel3}.

  \eqref{I:minusatrel2}
  Let $R$ be a serial symmetric relation on a
  nonempty set $W$. By seriality, $R(x)\ne\varnothing$
  for every $x\in W$. Further, by seriality and
  symmetry, every $x\in W$ belongs to $R(y)$ for
  some $y\in W$. Thus $\CS_R$ is a covering of $W$.

  Let $X\subseteq W$ and $x\in W$.
  By symmetry of $R$,
  \begin{align*}
    x\in I_{\CS_R}(X)
     & \iff \exists y\in W\;
    (x\in R(y)\subseteq X)      \\
     & \iff \exists y\in R(x)\;
    (R(y)\subseteq X)           \\
     & \iff x\in B_R(X).
  \end{align*}
  Similarly, by the definition of $\overline{C_-}$,
  \begin{align*}
    x\in\overline{C_-}(X)
     & \iff \exists y\in W\;
    (x\in R(y)\text{ and }R(y)\cap X\ne\varnothing) \\
     & \iff \exists y\in R(x)\;
    (R(y)\cap X\ne\varnothing)                      \\
     & \iff x\in D_R^2(X).
  \end{align*}
  This establishes~\eqref{E:minusatrel4}
  and~\eqref{E:minusatrel5}.
  Finally, using these identities
  and~\eqref{E:Cminusat}, we obtain
  \begin{align*}
    \overline{C_@}(X)
     & =I_{\CS_R}(X)\cup
    \overline{C_-}(X\setminus I_{\CS_R}(X)) \\
     & =B_R(X)\cup D_R^2(X\setminus B_R(X)) \\
     & =E_R(X).
  \end{align*}
  Thus~\eqref{E:minusatrel6} also holds.
\end{proof}

Lemma~\ref{L:minusatrel} motivates the following
translations from $\Lang$ into $\Langb$.

\begin{definition}\label{D:minusattranslation}
  For each $i\in\{-,@\}$, define a translation
  $\tau_i:\Lang\to\Langb$ inductively as follows:
  \begin{align*}
    \tau_i(\top)       & :=\top,                             \\
    \tau_i(p)          & :=p
    \qquad(p\in\mathsf{Prop}),                               \\
    \tau_i(\neg\alpha) & :=\neg\tau_i(\alpha),               \\
    \tau_i(\alpha\land\beta)
                       & :=\tau_i(\alpha)\land\tau_i(\beta), \\
    \tau_i(\lo\alpha)
                       & :=\lod\lo\tau_i(\alpha).
  \end{align*}
  For the upper modality, put
  \begin{align*}
    \tau_-(\td\alpha)
     & :=\lod\lod\tau_-(\alpha),    \\
    \tau_@(\td\alpha)
     & :=\lod\lo\tau_@(\alpha) \lor
    \lod\lod\bigl(
    \tau_@(\alpha)\land
    \neg\lod\lo\tau_@(\alpha)
    \bigr).
  \end{align*}
  For every $\Gamma\subseteq\Lang$, put
  $\tau_i[\Gamma]:=\{\tau_i(\alpha):\alpha\in\Gamma\}$.
\end{definition}

The translations yield the following deductive characterization.

\begin{theorem}[Deductive Characterization]
  \label{T:minusatKDB}
  For each $i\in\{-,@\}$ and every
  $\Gamma\cup\{\varphi\}\subseteq\Lang$,
  \begin{align}
    \Gamma\vdash_{\Hi}\varphi
    \quad\Longleftrightarrow\quad
    \Gamma\models_{C_i}\varphi
    \quad\Longleftrightarrow\quad
    \tau_i[\Gamma]\vdash_{\mathrm{KDB}}\tau_i(\varphi).
    \label{E:minusatKDB}
  \end{align}
\end{theorem}

\begin{proof}
  Fix $i\in\{-,@\}$. The first equivalence follows from
  Theorem~\ref{T:macomp}. For the second, we establish
  truth preservation between covering models and
  Kripke models based on $\mathrm{KDB}$-frames.

 Let $\mathfrak M=(W,\CS,V)$ be a covering model,
 and let $(W^*,R)$ be the serial symmetric frame
 constructed in the proof of
 Lemma~\ref{L:minusatrel}\eqref{I:minusatrel1}.
  Consider the Kripke model
  $\mathfrak N=(W^*,R,V^*)$, where $V^*(p):=V(p)$
  for every $p\in\mathsf{Prop}$.
  We show that, for every $\alpha\in\Lang$,
  \begin{align}
    \truth{\alpha}_{\mathfrak M}^{C_i}
    =\truth{\tau_i(\alpha)}_{\mathfrak N}^{\mathrm K}\cap W.
    \label{E:minusattruth1}
  \end{align}

  The proof is by induction on the structure of
  $\alpha$. The atomic and Boolean cases follow
  immediately from the definitions of $V^*$ and
  $\tau_i$. For the modal cases, suppose
  \eqref{E:minusattruth1} holds for $\alpha$ and put
  $X:=\truth{\tau_i(\alpha)}_{\mathfrak N}^{\mathrm K}$.
  By the induction hypothesis
  and~\eqref{E:minusatrel1},
  \begin{align*}
    \truth{\lo\alpha}_{\mathfrak M}^{C_i}
     & =I_{\CS}(X\cap W)                                           \\
     & =B_R(X)\cap W                                               \\
     & =\truth{\lod\lo\tau_i(\alpha)}_{\mathfrak N}^{\mathrm K}
    \cap W                                                         \\
     & =\truth{\tau_i(\lo\alpha)}_{\mathfrak N}^{\mathrm K}\cap W.
  \end{align*}

  Similarly, for the upper modality, using
  \eqref{E:minusatrel2} and~\eqref{E:minusatrel3},
  we obtain
  \begin{align*}
    \truth{\td\alpha}_{\mathfrak M}^{C_-}
     & =D_R^2(X)\cap W                                            \\
     & =\truth{\tau_-(\td\alpha)}_{\mathfrak N}^{\mathrm K}\cap W
    \qquad(i=-),                                                  \\
    \truth{\td\alpha}_{\mathfrak M}^{C_@}
     & =E_R(X)\cap W                                              \\
     & =\truth{\tau_@(\td\alpha)}_{\mathfrak N}^{\mathrm K}\cap W
    \qquad(i=@).
  \end{align*}
  The last equality in each case follows from
  Definition~\ref{D:minusattranslation} and the
  definitions of the relational operators.
  This completes the induction and
  establishes~\eqref{E:minusattruth1}.

  Conversely, let $\mathfrak N=(W,R,V)$ be a Kripke
  model based on a serial symmetric frame.
  By Lemma~\ref{L:minusatrel}\eqref{I:minusatrel2},
  $\CS_R=\{R(x):x\in W\}$ is a covering of $W$.
  Consider the covering model
  $\mathfrak M=(W,\CS_R,V)$.
  Using identities~\eqref{E:minusatrel4}--
  \eqref{E:minusatrel6}, an induction on the
  structure of $\alpha$, analogous to the one above,
  gives
  \begin{align}
    \truth{\alpha}_{\mathfrak M}^{C_i}
    =\truth{\tau_i(\alpha)}_{\mathfrak N}^{\mathrm K}
    \qquad(\alpha\in\Lang).
    \label{E:minusattruth2}
  \end{align}

  It follows from~\eqref{E:minusattruth1}
  and~\eqref{E:minusattruth2} that, for every
  $\Gamma\cup\{\varphi\}\subseteq\Lang$,
  \begin{align*}
    \Gamma\models_{C_i}\varphi
    \quad\Longleftrightarrow\quad
    \tau_i[\Gamma] \semcon{\mathrm K}{\mathrm{KDB}} \tau_i(\varphi).
  \end{align*}
  The soundness and strong completeness of $\mathrm{KDB}$
  yield the second equivalence in~\eqref{E:minusatKDB}.
\end{proof}

\begin{corollary}\label{Cor:minusatFMP}
  Both $\operatorname{Log}(C_-)$ and
  $\operatorname{Log}(C_@)$ have the finite-model
  property and are decidable.
\end{corollary}

\begin{proof}
  By Theorem~\ref{T:minusatKDB} and
  Lemma~\ref{L:minusatrel}, the finite-model
  property of $\mathrm{KDB}$ carries over to both
  logics. Decidability follows from
  Theorem~\ref{T:minusatKDB}, since the translations
  $\tau_i$ are computable and $\mathrm{KDB}$
  is decidable.
\end{proof}

The translation-based characterizations do not
resolve the question of finite axiomatizability
of the original logics in $\Lang$.

\section{Conclusion and Open Problems}
\label{S:conclusion}

In this article, we have obtained sound and strongly
complete deductive systems for five covering systems
and established the finite-model property and
decidability of the corresponding logics.
The principal results are summarized in
Table~\ref{Tab:summary}, while
Table~\ref{Tab:modalproperties} compares the
one-modal fragments of these logics.

\begin{table}[htbp]
  \centering
  \caption{Summary of the results. A finite basis means
    a deductive system with finitely many axiom schemes
    and inference rules in the indicated modal language.
    ``Open'' indicates that the existence of such a basis
    remains unresolved, and a dash indicates that no
    relational translation is established here.}
  \label{Tab:summary}
  \small
  \begin{tabular}{@{}llllll@{}}
    \toprule
    System & Language & Finite basis & Translation
           & FMP      & Decidable                                 \\
    \midrule
    $P_2$  & $\Langb$ & Yes          & $\mathrm{KTB}$ & Yes & Yes \\
    $C_3$  & $\Langb$ & Yes          & $\mathrm{S4}$  & Yes & Yes \\
    $C_+$  & $\Lang$  & Yes          & --             & Yes & Yes \\
    $C_-$  & $\Lang$  & Open         & $\mathrm{KDB}$ & Yes & Yes \\
    $C_@$  & $\Lang$  & Open         & $\mathrm{KDB}$ & Yes & Yes \\
    \bottomrule
  \end{tabular}
\end{table}

\begin{table}[htbp]
  \centering
  \caption{Deductive characterizations and modal properties
    of the one-modal fragments. Entries naming deductive
    systems give exact characterizations, with $\tu$ as
    the necessity modality in $\Langu$. A dash indicates
    that the fragment is not part of the corresponding
    language.}
  \label{Tab:modalproperties}
  \small
  \setlength{\tabcolsep}{6pt}
  \renewcommand{\arraystretch}{1.15}
  \begin{tabular}{@{}lll@{}}
    \toprule
    System & $\Langb$-fragment                    & $\Langu$-fragment \\
    \midrule
    $P_2$  & $\Hc^\square$ (monotonic, nonnormal) & --                \\
    $C_3$  & $\HC$ (monotonic, nonnormal)         & --                \\
    $C_+$  & $\Hc^\square$ (monotonic, nonnormal)
           & $\mathrm{S4}$                                            \\
    $C_-$  & $\Hc^\square$ (monotonic, nonnormal)
           & $\mathrm{KTB}$                                           \\
    $C_@$  & $\Hc^\square$ (monotonic, nonnormal)
           & Nonmonotonic                                             \\
    \bottomrule
  \end{tabular}
\end{table}

It is worth noting that, despite the different modal
properties of $\tu$ under $C_-$ and $C_@$ semantics,
a uniform canonical construction suffices to establish
strong completeness for both systems.

Unlike the five covering systems studied in this article,
neither $C_*$ nor $C_\#$ has the finite-model property
with respect to the class of all covering spaces.
For every finite covering space $(W,\CS)$,
$\md_{\CS}(x)\ne\varnothing$ for every $x\in W$,
and hence $x\in M_{\CS}(x)$. Since
$X=I_{\CS}(X)\cup B_X$, it follows that
\begin{align*}
	X\subseteq\overline{C_*}(X)
	\quad\text{and}\quad
	X\subseteq\overline{C_\#}(X)
\end{align*}
for every $X\subseteq W$. Consequently,
$p\rightarrow\td p$ and $\td\top$ are valid
over finite covering spaces under both $C_*$
and $C_\#$ semantics.

Consider, however, the covering space $(\mathbb R,\CS)$,
where $\CS$ consists of all nonempty bounded open
intervals. Since every block containing a point $x$
properly contains another block containing $x$, we have
$M_{\CS}(x)=\varnothing$ for every $x\in\mathbb R$.
Hence $\overline{C_\#}(\mathbb R)=\varnothing$,
and $\td\top$ is not valid under $C_\#$ semantics.
Moreover, taking $V(p)=\{0\}$, we have
\[
  I_{\CS}(\{0\})=\overline{C_*}(\{0\})=\varnothing.
\]
Thus, $p\rightarrow\td p$ is not valid under $C_*$
semantics. For both systems, therefore, the set of formulas valid over finite
covering spaces strictly contains the set of formulas valid over
arbitrary covering spaces.

The above counterexamples rely on the fact that
$M_{\CS}(x)$ may be empty in an infinite covering
space. It is therefore natural to investigate the
logics of $C_*$ and $C_\#$ over the class of covering
spaces $(W,\CS)$ satisfying $M_{\CS}(x)\ne\varnothing$
for every $x\in W$. In particular, one may ask whether
the corresponding logics have the finite-model
property and admit sound and strongly complete
deductive systems.

The following questions also remain open:
\begin{enumerate}
	\item Do $\operatorname{Log}(C_-)$ and
	$\operatorname{Log}(C_@)$ admit finite bases
	in $\Lang$?
	
	\item Does the $\Langu$-fragment of
	$\operatorname{Log}(C_@)$ admit a finite basis?
	
	\item Are the axiom schemes of $\HC$ independent?
	Does $\operatorname{Log}(C_3)$ admit a smaller basis?
	
	\item Can sound and strongly complete deductive
	systems be obtained for $C_*$, $C_\#$ and
	$C_\%$ over arbitrary covering spaces?
\end{enumerate}

\newcommand{\doi}[1]{\href{https://doi.org/#1}{doi:\nolinkurl{#1}}}

\end{document}